%% file: rank-degree-unitary.tex
\documentclass[a4paper]{amsart}
\usepackage{amscd, amssymb, color, booktabs, chemarrow}
\usepackage{myown}

\usepackage{harpoon}
\usepackage{newtxtext,newtxmath}
\title{Character Ranks and Degree Bounds for Finite Unitary Groups}
\author{Shu-Yen Pan}
\address{Department of Mathematics,
National Tsing Hua University, Hsinchu 300, Taiwan}
\email{sypan@math.nthu.edu.tw}


\date{\today}

\begin{document}

\begin{abstract}
The dimension of an irreducible representation of a finite unitary group
${\rm U}_n(q)$ defined over a finite field of $q$ elements where $q$ is a power of an odd prime
is a polynomial in $q$.
In this article, we give the maximum value and the minimum value
of the degrees of the polynomials for irreducible representations of a given $\Theta$-rank $k$.
\end{abstract}

\maketitle
\tableofcontents

\input sect01

\input sect02
\input sect03

\input sect04

\input sect05

\input sect06

\bibliography{refer}
\bibliographystyle{amsalpha}

\end{document}

%% file: sect01.tex
\section{Introduction}

\subsection{}
Let $\Irr(\rmU_n(q))$ denote the set of (isomorphism classes of) irreducible representations of
finite unitary group $\rmU_n(q)$ defined over a finite field $\bfF_q$ of $q$ elements where $q$ is a power of an odd prime.
For $\rho\in\Irr(\rmU_n(q))$, a non-negative integer called the \emph{$\Theta$-rank},
denoted by $\Theta\text{\rm -rk}(\rho)$, is defined in \cite{gurevich-howe-rank}
(called the \emph{tensor rank} there).
It is known that $0\leq\Theta\text{\rm -rk}(\rho)\leq n$ (\cf.~\cite{pan-theta-rank}).

The dimension $\dim(\rho)$ of $\rho$ is a polynomial in $q$ whose degree will be denoted by $\deg_q(\rho)$.
The purpose of this article is to determine the maximum and minimum values of
$\deg_q(\rho)$ among all irreducible representations $\rho\in\Irr(\rmU_n(q))$ with $\Theta\text{\rm -rk}(\rho)=k$,
i.e., to determine the values
\begin{align*}
\overline\deg_q(\rmU_n)^k
&:= \max\{\,\deg_q(\rho)\mid\rho\in\Irr(\rmU_n(q)),\ \Theta\text{\rm -rk}(\rho)=k\,\}; \\
\underline\deg_q(\rmU_n)^k
&:= \min\{\,\deg_q(\rho)\mid\rho\in\Irr(\rmU_n(q)),\ \Theta\text{\rm -rk}(\rho)=k\,\}.
\end{align*}

\subsection{}
To analyze certain random walks on a finite group $G$, it is important to investigate
the \emph{character ratio}
\[
\frac{|\chi_\rho(g)|}{\dim(\rho)}
\]
where $g\in G$ and $\chi_\rho$ denotes the character of an irreducible representation $\rho$ of $G$.
For $G=\GL_n(q)$, by estimating the value $\deg_q(\rho)$ for $\rho$ of a given tensor rank $k$
(\cf.~\cite{gurevich-howe-harmonic} theorem 2.2.1),
Gurevich-Howe are able to estimate the above character ratio when $g$ is in the minimal unipotent class.
Therefore, our result should be helpful for generalizing Gurevich-Howe's estimation to finite unitary groups.
This is the motivation of this work.

\subsection{}
It is shown by Lusztig that the set $\Irr(\rmU_n(q))$ admits a partition
\[
\Irr(\rmU_n(q))=\bigcup_{(s)\subset\rmU_n(q)}\cale(\rmU_n(q),(s))
\]
indexed by conjugacy classes $(s)$ of semisimple simple elements $s$ in $\rmU_n(q)$.
Each subset $\cale(\rmU_n(q),(s))$ is called a \emph{Lusztig series} for $\rmU_n$,
and the elements in $\cale(\rmU_n(q),(1))$ are called \emph{unipotent representations}.
It is known that $0\leq\Theta\text{\rm -rk}(\rho)<n$ for $\rho\in\cale(\rmU_n(q),(1))$.
Now for $0\leq k<n$, we define
\begin{align*}
\overline\deg_q(\rmU_n)_1^k
&= \max\{\,\deg_q(\rho)\mid\rho\in\cale(\rmU_n(q),(1)),\ \Theta\text{\rm -rk}(\rho)=k\,\}; \\
\underline\deg_q(\rmU_n)_1^k
&= \min\{\,\deg_q(\rho)\mid\rho\in\cale(\rmU_n(q),(1)),\ \Theta\text{\rm -rk}(\rho)=k\,\}.
\end{align*}
Our first main result is the following  theorem on the maximum and minimum values of
degrees in $q$ of unipotent representations of $\Theta$-rank $k$:

\begin{thm}\label{0408}
Let $n,k$ be integers such that $0\leq k<n$.
Then
\begin{align*}
\overline\deg_q(\rmU_n)_1^k &=k(n-k)+\tfrac{1}{2}k(k-1), \\
\underline\deg_q(\rmU_n)_1^k &=\tfrac{1}{2}(k+k_0)(n-k_0)
\end{align*}
where $k_0\equiv k\pmod{n-k}$ and $0\leq k_0<n-k$.
\end{thm}
The proof of the theorem is in Subsection~\ref{0418} with the help from the result in \cite{pan-degree-difference}.
Roughly speaking, an irreducible representation $\rho'\in\Irr(\rmU_n(q))$ of $\Theta$-rank $k$
is of the form $\chi'\underline\theta(\rho)$ for some linear character $\chi'$ of
$\rmU_n(q)$ and some \emph{$(n-k)$-admissible representation} $\rho$ of $\rmU_k(q)$
where $\underline\theta$ which extends the $\eta$-correspondence defined in \cite{gurevich-howe}
is a sub-relation of the $\Theta$-correspondence for the dual pair $(\rmU_k,\rmU_n)$.
Moreover, we have the relation
\[
\deg_q(\rho')=\deg_q(\rho)+k(n-k)
\]
(\cf.~Proposition~\ref{0304} and Proposition~\ref{0306}) which will be used extensively
to compute the maximum value and minimum value of $\deg_q(\rho')$.

\subsection{}
Next we extend our result to general irreducible characters by using the Jordan decomposition of representations as follows.
It is shown by Lusztig that there exists a bijection
\[
\grL_s\colon\cale(\rmU_n(q),(s))\longrightarrow\cale(C_{\rmU_n(q)}(s),(1))
\]
where $C_{\rmU_n(q)}(s)$ denotes the centralizer of $s$ in $\rmU_n(q)$.
Moreover, it is known that
\[
\deg_q(\rho)=\deg_q(\grL_s(\rho))+\deg_q(|\rmU_n(q)|_{p'})-\deg_q(|C_{\rmU_n(q)}(s)|_{p'})
\]
for $\rho\in\cale(\rmU_n(q),(s))$ where $|G|_{p'}$ denotes the greatest factor of $|G|$ not divided by $p$.
Then we can obtain our second main result:

\begin{thm}\label{0606}
Suppose that $k=0$ if $n=1$; and $0\leq k\leq n$ if $n\geq 2$.
Then
\begin{align*}
\overline\deg_q(\rmU_n)^k &=k(n-k)+\frac{1}{2}k(k-1)\\
\underline\deg_q(\rmU_n)^k &=\begin{cases}
27, & \text{if $k=n=9$};\\
\frac{1}{4}(n^2+6n-15), & \text{if $k=n\geq 3$, $k$ odd and $k\neq 9$};\\
k(n-k)+\frac{1}{4}(k-1)(k+3), & \text{if\/ $\frac{2}{3}n\leq k<n$ and $k$ odd};\\
k(n-k)+\frac{1}{4}k^2, & \text{if\/ $\frac{2}{3}n\leq k\leq n$ and $k$ even};\\
(3k-n)(n-k), & \text{if\/ $\frac{1}{2}n\leq k<\frac{2}{3}n$};\\
k(n-k), & \text{if\/ $0\leq k<\frac{1}{2}n$}.
\end{cases}
\end{align*}
\end{thm}
The proof of the theorem is in Subsection~\ref{0505}.
For $\rho\in\Irr(\rmU_n(q))$ with $\Theta\text{\rm -rk}(\rho)=k$,
an upper bound and a lower bound of $\dim(\rho)$ are given in \cite{GLT01}.
It is interesting to compare their estimation with Theorem~\ref{0606}.
A comparison is given in Remark~\ref{0601}.

\subsection{}
The contents of this article are organized as follows.
In Section 2 we introduce some basic notations and describe the parametrization of unipotent
by Lusztig's symbols.
In Section 3 we introduce the notion of \emph{$\ell$-admissible} unipotent representations
and define an $\ell$-admissible symbol $\Lambda^d_{k,\ell}$ whose $\rmU$-rank is $k$
and whose absolute value of defect is $d$.
Moreover we show that $\Lambda^d_{k,\ell}$ has the smallest degree in $q$ among
all $\ell$-admissible symbols of the same $\rmU$-rank and the same defect.
In Section 4 we prove Theorem~\ref{0408}.
In Section 5 we recall the Jordan decomposition of representations for finite unitary groups.
In the final section we prove Theorem~\ref{0606}.

%% file: sect02.tex
\section{Unipotent Characters}

\subsection{Basic notations}

Let $\bfG=\rmU_n$ over a finite field $\bfF_q$ where $q$ is a power of an odd prime $p$.
Let $|G|$ denote the order of the group $G$ of rational points and let $|G|_{p'}$ denote
the part of $|G|$ prime to $p$.

For a polynomial $f$ in $q$, let $\deg_q(f)$ denote the degree of $f$.
It is well known that
\[
\deg_q(|\GL_n|_{p'})=\deg_q(|\rmU_n|_{p'})=\frac{1}{2}n(n+1).
\]
For an irreducible representation $\rho\in\Irr(G)$,
$\dim(\rho)$ is a polynomial in $q$, for simplicity, we denote
\[
\deg_q(\rho)=\deg_q(\dim(\rho)).
\]

\subsection{$\beta$-sets, partitions and symbols}
Let $\mu=[\mu_1,\ldots,\mu_m]$ (where $\mu_1\geq\mu_2\geq\cdots\geq\mu_m\geq 0$) be a partition,
and let $|\mu|=\mu_1+\cdots+\mu_m$ denote the sum of its parts.
A $\beta$-set $A=\{a_1,a_2,\ldots,a_m\}$ is a finite set of non-negative integers
written in strictly decreasing order (i.e., $a_1>a_2>\cdots>a_m\geq 0$).
We define a mapping $\Upsilon$ from $\beta$-sets to partitions by
\[
\Upsilon\colon\{a_1,a_2,\ldots,a_m\}\mapsto [a_1-(m-1),a_2-(m-2),\ldots,a_{m-1}-1,a_m].
\]

For a $\beta$-set $X=\{x_1,x_2,\ldots,x_m\}$ of $m$ elements such that $|\Upsilon(X)|=n$
(i.e., $\Upsilon(X)$ is a partition of $n$), we define
\begin{equation}\label{0201}
\deg_q(X)
=\sum_{i=1}^m (m-i)x_i-\sum_{i=1}^m \frac{1}{2}x_i(x_i+1)+\frac{1}{2}n(n+1)-\frac{1}{6}m(m-1)(m-2).
\end{equation}

\begin{lem}\label{0207}
For $X=\{x_1\},\{x_1,0\}$, we have $\deg_q(X)=0$.
\end{lem}
\begin{proof}
First suppose that $X=\{x_1\}$.
Now $m=1$, $\Upsilon(X)=[x_1]$ and $n=|\Upsilon(X)|=x_1$.
Then (1) follows from (\ref{0201}) immediately.

Next suppose that $X=\{x_1,0\}$.
Then $m=2$, $\Upsilon(X)=[x_1-1,0]$ and $n=|\Upsilon(X)|=x_1-1$.
By (\ref{0201}), we have $\deg_q(X)=x_1-\frac{1}{2}x_1(x_1+1)+\frac{1}{2}(x_1-1)x_1=0$.
\end{proof}

\begin{lem}\label{0205}
Let $X=\{x_1,\ldots,x_m\}$ and $X'=\{x'_1,\ldots,x'_m\}$ be two $\beta$-sets of $m$ elements such that
$|\Upsilon(X)|=|\Upsilon(X')|=n$.
Suppose that there are two indices $k<l$ such that $x'_k=x_k+1$, $x'_l=x_l-1$,
and $x'_i=x_i$ for every $i\neq k,l$.
Then $\deg_q(X')<\deg_q(X)$.
\end{lem}
\begin{proof}
We have
\begin{align*}
(m-k)(x_k+1)-\frac{1}{2}(x_k+1)(x_k+2)-(m-k)x_k+\frac{1}{2}x_k(x_k+1)
&=m-k-x_k-1, \\
(m-l)(x_l-1)-\frac{1}{2}(x_l-1)x_l-(m-l)x_l+\frac{1}{2}x_l(x_l+1)
&=l-m+x_l.
\end{align*}
Because $x_1>x_2>\cdots>x_m$, we must have $x_k-x_l\geq l-k$,
and hence $\deg_q(X')-\deg_q(X)=l-k+(x_l-x_k)-1<0$.
\end{proof}

\subsection{Symbols for a unitary group}
A \emph{bi-partition} $\Sigma=\sqbinom{\mu}{\nu}$ is an ordered pair of two partitions.
For a bi-partition $\Sigma=\sqbinom{\mu}{\nu}$, we define its \emph{size} by $|\Sigma|=|\mu|+|\nu|$
and its \emph{transpose} by $\Sigma^\rmt=\sqbinom{\nu}{\mu}$.
For a non-negative integer $n$, let $\calp_2(n)$ denotes the set of bi-partitions of
size $n$.

A \emph{symbol} $\Lambda=\binom{A}{B}$ is an ordered pair of two $\beta$-sets.
For a symbol $\Lambda=\binom{a_1,a_2,\ldots,a_{m_1}}{b_1,b_2,\ldots,b_{m_2}}$,
we define its \emph{defect} ${\rm def}(\Lambda)$ and its \emph{\rmU-rank} ${\rm rk}_\rmU(\Lambda)$ by
\begin{align}\label{0402}
\begin{split}
{\rm def}(\Lambda) &= m_1-m_2, \\
{\rm rk}_\rmU(\Lambda) &= \sum_{i=1}^{m_1} 2a_i+\sum_{j=1}^{m_2} 2b_j
+\frac{1}{2}\bigl[|m_1-m_2|-(m_1+m_2)(m_1+m_2-2)\bigr].
\end{split}
\end{align}
Moreover, we define its \emph{transpose} by $\binom{A}{B}^\rmt=\binom{B}{A}$.
On the set of symbols, we define an equivalence relation generated by
\[
\binom{a_1,a_2,\ldots,a_{m_1}}{b_1,b_2,\ldots,b_{m_2}}\sim
\binom{a_1+1,a_2+1,\ldots,a_{m_1}+1,0}{b_1+1,b_2+1,\ldots,b_{m_2}+1,0}.
\]
It is not difficult to see that $\rmU$-rank and defect are invariant under this equivalence
relation.
Let $\cals$ denote the set of equivalence classes of symbols,
and let $\cals_{n,\delta}\subset\cals$ denote the subset of symbols
of $\rmU$-rank $n$ and defect $\delta$.

We define a mapping $\Upsilon$ from a symbol to a bi-partition by
\begin{equation}
\Upsilon\colon\binom{a_1,\ldots,a_{m_1}}{b_1,\ldots,b_{m_2}}\mapsto
\sqbinom{a_1-(m_1-1),a_2-(m_1-2),\ldots,a_{m_1-1}-1,a_{m_1}}
{b_1-(m_2-1),b_2-(m_2-2),\ldots,b_{m_2-1}-1,b_{m_2}}.
\end{equation}
It is not difficult to check that
\begin{equation}\label{0206}
{\rm rk}_\rmU(\Lambda)=2|\Upsilon(\Lambda)|+\frac{1}{2}\delta(\delta+1)
\end{equation}
where $\delta=|{\rm def}(\Lambda)|$, and $\Upsilon$ induces a bijection from
$\cals_{n,\delta}$ onto $\calp_2\left((n-|\delta|(|\delta|+1)/2)/2\right)$.
The inverse map $\Upsilon^{-1}\colon\calp_2(t)\rightarrow\cals_{2t+|\delta|(|\delta|+1)/2,\delta}$
can described as follows.
For $\Sigma=\sqbinom{\mu}{\nu}\in\calp_2(t)$, by adding several $0$'s if necessary,
we may write $\Sigma=\sqbinom{\mu_1,\mu_2,\ldots,\mu_{m+\delta}}{\nu_1,\nu_2,\ldots,\nu_m}$.
Then
\begin{equation}\label{0204}
\Upsilon^{-1}(\Sigma)
=\binom{\mu_1+(m+\delta-1),\mu_2+(m+\delta-2),\ldots,\mu_{\mu+\delta-1}+1,\mu_{m+\delta}}
{\nu_1+(m-1),\nu_2+(m-2),\ldots,\nu_{m-1}+1,\nu_m}
\end{equation}

Let $\cals_{\rmU_n}$ denote the set of symbols $\Lambda\in\cals$ such that
\begin{itemize}
\item ${\rm rk}_\rmU(\Lambda)=n$;

\item ${\rm def}(\Lambda)$ is either even and non-negative, or odd and negative.
\end{itemize}
There exists a bijection from $\cals_{\rmU_n}$ to $\cals(\rmU_n(q),(1))$ denoted by
$\Lambda\mapsto\rho_\Lambda$ (\cf.~\cite{FS}, see also \cite{pan-eta-unitary} \S 2.2).
For a symbol $\Lambda=\binom{a_1,a_2,\ldots,a_{m_1}}{b_1,b_2,\ldots,b_{m_2}}\in\cals_{\rmU_n}$,
we define three $\beta$-sets $X^0_\Lambda,X^1_\Lambda,X_\Lambda$ by
\begin{align}\label{0404}
\begin{split}
X^0_\Lambda &=\begin{cases}
\{2b_1,2b_2,\ldots,2b_{m_2}\}, & \text{if ${\rm def}(\Lambda)$ is even};\\
\{2a_1,2a_2,\ldots,2a_{m_1}\}, & \text{if ${\rm def}(\Lambda)$ is odd},
\end{cases} \\
X^1_\Lambda &=\begin{cases}
\{2a_1+1,2a_2+1,\ldots,2a_{m_1}+1\}, & \text{if ${\rm def}(\Lambda)$ is even};\\
\{2b_1+1,2b_2+1,\ldots,2b_{m_2}+1\}, & \text{if ${\rm def}(\Lambda)$ is odd},
\end{cases} \\
X_\Lambda &=X^0_\Lambda\cup X^1_\Lambda.
\end{split}
\end{align}
Then we define $\deg_q(\Lambda)=\deg_q(X_\Lambda)$.
It is easy to check that $X_\Lambda$ has $m_1+m_2$ elements and $|\Upsilon(X_\Lambda)|=n$.
The following lemma can found in \cite{pan-eta-unitary} proposition~2.16 and lemma~2.26:

\begin{lem}\label{0403}
For $\Lambda\in\cals_{\rmU_n}$,
we have $\deg_q(\rho_\Lambda)=\deg_q(X_\Lambda)$.
\end{lem}

\begin{cor}\label{0202}
Let $\rho_d$ denote the unique cuspidal unipotent representation of\/ $\rmU_n(q)$ where $n=d(d+1)/2$
for $d\in\bbZ_{\geq 0}$.
Then
\[
\deg_q(\rho_d)
=\frac{1}{24}(d-1)d(d+1)(3d+2).
\]
In particular, $\deg_q(\rho_0)=\deg_q(\rho_1)=0$ and $\deg_q(\rho_2)=2$.
\end{cor}
\begin{proof}
It is known that $\rho_d=\rho_\Lambda$ where
\[
\Lambda=\begin{cases}
\binom{-}{d-1,d-2,\ldots,0}, & \text{if $d$ is odd};\\
\binom{d-1,d-2,\ldots,0}{-}, & \text{if $d$ is even}.
\end{cases}
\]
Hence, $X_\Lambda=\{2d-1,2d-3,\ldots,1\}$, i.e.,
$x_i=2d-2i+1$ for $i=1,2,\ldots,d$.
Now $m=d$, $n=d(d+1)/2$, $x_i(d-i-(x_i+1)/2)=-x_i=2i-1-2d$.
Then by Lemma~\ref{0403}, we have
\begin{align*}
\deg_q(\Lambda)
&=\sum_{i=1}^d(2i-1-2d)+\frac{1}{8}d(d+1)(d^2+d+2)-\frac{1}{6}d(d-1)(d-2) \\
&=\frac{1}{24}(d-1)d(d+1)(3d+2).
\end{align*}
\end{proof}

\begin{rem}
In fact, the dimension $\dim(\rho_d)$ is already known in \cite{lg-CBMS}.
\end{rem}

\subsection{$\Theta$-rank of a unipotent representation}
Let $(\bfG,\bfG')=(\rmU_k,\rmU_n)$ be a reductive dual pair of finite unitary groups.
We define a relation $\calb_{\bfG,\bfG'}$ between $\cals_{\bfG}$ and $\cals_{\bfG'}$ as follows:
\begin{itemize}
\item if $n-k$ is even, we define
\begin{multline*}
\calb_{\bfG,\bfG'}
:=\Biggl\{\,(\Lambda,\Lambda')\in\cals_{\bfG}\times\cals_{\bfG'}
\mid\nu\preccurlyeq\mu',\ \nu'\preccurlyeq\mu,\\
{\rm def}(\Lambda')=\begin{cases}
0, & \text{if ${\rm def}(\Lambda)=0$};\\
-{\rm def}(\Lambda)+1, & \text{if ${\rm def}(\Lambda)\neq 0$}
\end{cases}\,\Biggr\};
\end{multline*}
\item if $n-k$ is odd, we define
\[
\calb_{\bfG,\bfG'}
:=\{\,(\Lambda,\Lambda')\in\cals_{\bfG}\times\cals_{\bfG'}
\mid\mu\preccurlyeq\nu',\ \mu'\preccurlyeq\nu,
\ {\rm def}(\Lambda')=-{\rm def}(\Lambda)-1\,\};
\]
\end{itemize}
where $\Upsilon(\Lambda)=\sqbinom{\mu}{\nu}$ and $\Upsilon(\Lambda')=\sqbinom{\mu'}{\nu'}$,
and the relation $\mu\preccurlyeq\nu$ for $\mu=[\mu_1,\mu_2,\ldots]$ and $\nu=[\nu_1,\nu_2,\ldots]$
is given by
\begin{equation}
\mu\preccurlyeq\nu\quad\text{ if \ }\nu_1\geq\mu_1\geq\nu_2\geq\mu_2\geq\cdots.
\end{equation}

Let $\omega^\psi_{\bfG,\bfG'}$ denote the Weil representation (with respect to a nontrivial additive character $\psi$ of $\bfF_q$)
for the dual pair $(\bfG,\bfG')$.
It is known that
\[
\omega^\psi_{\bfG,\bfG'}=\bigoplus_{\rho\in\Irr(G),\ \rho'\in\Irr(G')}m_{\rho,\rho'}\rho\otimes\rho'
\]
where $m_{\rho,\rho'}=0,1$.
Then we define a relation
\[
\Theta^\psi_{\bfG,\bfG'}=\{\,(\rho,\rho')\in\Irr(G)\times\Irr(G')\mid m_{\rho,\rho'}\neq 0\,\}
\]
between $\Irr(G)$ and $\Irr(G')$.
This relation is called the \emph{$\Theta$-correspondence} for the dual pair $(\bfG,\bfG')$.
For $\rho\in\Irr(G)$, we define
\[
\Theta(\rho)=\{\,\rho'\in\Irr(G')\mid(\rho,\rho')\in\Theta^\psi_{\bfG,\bfG'}\,\}.
\]
It is known that the unipotent representations are preserved by the $\Theta$-correspondence
(\cf.\ \cite{adams-moy}) and the unipotent part of the correspondence is denoted by
\[
\Theta_{\bfG,\bfG',1}=\Theta^\psi_{\bfG,\bfG'}\cap(\cale(G,(1))\times\cale(G',(1))).
\]
Then it is known that
\[
\Theta_{\bfG,\bfG',1}=\sum_{(\Lambda,\Lambda')\in\calb_{\bfG,\bfG'}}\rho_\Lambda\otimes\rho_{\Lambda'}
\]
(\cf.~\cite{pan-preservation} \S 2.4).

Now we recall some result on $\underline\theta$-correspondence for unitary dual pairs $(\bfG,\bfG')$
from \cite{pan-eta}.
Recall that ${\rm def}(\Lambda)$ is either even and non-negative, or odd and negative.
Let $d=|{\rm def}(\Lambda)|$ and $d'=|{\rm def}(\Lambda')|$.
Suppose that $(\Lambda,\Lambda')\in\calb_{\bfG,\bfG'}$.
Then the relation between $d,d'$ is given by
\[
d'=\begin{cases}
0, & \text{if $n-k+d$ even and $d=0$};\\
d-1, & \text{if $n-k+d$ even and $d\neq 0$ };\\
d+1, & \text{if $n-k+d$ odd}.
\end{cases}
\]
We define an integer $\tau$ by
\begin{align}
\begin{split}
\tau
=|\Upsilon(\Lambda')|-|\Upsilon(\Lambda)|
&=\frac{1}{2}\biggl[n-\frac{1}{2}d'(d'+1)\biggr]-\frac{1}{2}\biggl[k-\frac{1}{2}d(d+1)\biggr] \\
&=\begin{cases}
\frac{1}{2}(n-k+d), & \text{if $n-k+d$ is even};\\
\frac{1}{2}(n-k-d-1), & \text{if $n-k+d$ is odd}.
\end{cases}
\end{split}
\end{align}
Note that $\tau$ depends only on $n,k,d$ but not on $\Lambda,\Lambda'$.

Let $\Lambda\in\cals_{\bfG}$, and let $d=|{\rm def}(\Lambda)|$.
If $\tau\geq 0$, we define a symbol $\underline\theta(\Lambda)\in\cals_{\bfG'}$ by
\[
\Upsilon(\underline\theta(\Lambda))
=\begin{cases}
\Upsilon(\Lambda)^\rmt\cup\sqbinom{\tau}{-}, & \text{if $n-k$ is even};\\
\Upsilon(\Lambda)^\rmt\cup\sqbinom{-}{\tau}, & \text{if $n-k$ is odd}.
\end{cases}
\]
It is easy to check that $(\Lambda,\underline\theta(\Lambda))\in\calb_{\bfG,\bfG'}$.
If $\rho_{\Lambda}\in\cale(G,(1))$ and $\tau\geq 0$, we define
$\underline\theta(\rho_\Lambda)\in\cale(G',(1))$ by
$\underline\theta(\rho_{\Lambda})=\rho_{\underline\theta(\Lambda)}$.
Then $(\rho_\Lambda,\underline\theta(\rho_\Lambda))$ is in $\Theta_{\bfG,\bfG',1}$. 

%% file: sect03.tex
\section{$\ell$-admissible Symbols}

\subsection{$\ell$-admissible unipotent representations of a unitary group}\label{0301}
Let $\Lambda\in\cals_{\rmU_k}$ and write
$\Lambda=\binom{a_1,a_2,\ldots,a_{m_1}}{b_1,b_2,\ldots,b_{m_2}}$,
$\Upsilon(\Lambda)=\sqbinom{\mu_1,\mu_2,\ldots,\mu_{m_1}}{\nu_1,\nu_2,\ldots,\nu_{m_2}}$.
For a non-negative integer $\ell$,
a symbol $\Lambda\in\cals_{\rmU_k}$ is called \emph{$\ell$-admissible} if
the following conditions hold:
\begin{equation}\label{0409}
\begin{cases}
\mu_1\leq\frac{1}{2}(\ell-d),\ \nu_1\leq\frac{1}{2}(\ell+d), & \text{if $\ell$ is even, $d$ is even};\\
\mu_1\leq\frac{1}{2}(\ell+d+1),\ \nu_1\leq\frac{1}{2}(\ell-d-1), & \text{if $\ell$ is even, $d$ is odd};\\
\mu_1\leq\frac{1}{2}(\ell-d-1),\ \nu_1\leq\frac{1}{2}(\ell+d+1), & \text{if $\ell$ is odd, $d$ is even};\\
\mu_1\leq\frac{1}{2}(\ell+d),\ \nu_1\leq\frac{1}{2}(\ell-d), & \text{if $\ell$ is odd, $d$ is odd}
\end{cases}
\end{equation}
where $d=|{\rm def}(\Lambda)|$.
It is not difficult to see that if $\Lambda$ is $\ell$-admissible, then it is also $\ell'$-admissible
for any integer $\ell'\geq\ell$.
A unipotent representation $\rho_\Lambda$v of $\rmU_k(q)$ is called \emph{$\ell$-admissible}
if $\Lambda\in\cals_{\rmU_k}$ is $\ell$-admissible.

Recall that from \cite{pan-theta-rank} \S 3.1,
the \emph{$\Theta$-rank} of $\rho'\in\Irr(\rmU_n(q))$ is defined by
\begin{multline}
\Theta\text{\rm -rk}(\rho')
=\min\{\,k\mid\rho'\chi'\in\Theta(\rho)\text{ for some }\rho\in\Irr(\rmU_k(q))\\
\text{and some linear character }\chi'\in\Irr(\rmU_n(q))\,\}.
\end{multline}

The following proposition is from \cite{pan-degree-difference}:

\begin{prop}\label{0304}
Let $k,\ell$ be non-negative integers.
\begin{enumerate}
\item[(i)] If $\ell\geq d$, the cuspidal unipotent representation $\rho_d$ of\/ $\rmU_k(q)$ where
$k=d(d+1)/2$ is $\ell$-admissible.

\item[(ii)] If $\rho\in\cale(\rmU_k(q),(1))$ is $\ell$-admissible,
then $\underline\theta(\rho)$ is defined for the dual pair $(\rmU_k,\rmU_{k+\ell})$.
Moreover, $\underline\theta(\rho)$ is of\/ $\Theta$-rank $k$ and
\begin{equation}\label{0302}
\deg_q(\underline\theta(\rho))=\deg_q(\rho)+k\ell.
\end{equation}

\item[(iii)] A unipotent representation $\rho'$ of\/ $\rmU_{k+\ell}(q)$ is of\/ $\Theta$-rank $k$ if and only if
there exists an $\ell$-admissible unipotent representation
$\rho$ of\/ $\rmU_k(q)$ such that $\rho'=\underline\theta(\rho)$.
\end{enumerate}
\end{prop}

\begin{exam}
Let $\rho_d$ denote the cuspidal unipotent representation of $\rmU_k(q)$ for $k=d(d+1)/2$.
It is not difficult to check that $\rho_d$ is $(d+1)$-admissible,
$\rho_{d+1}=\underline\theta(\rho_d)\in\cale(\rmU_{k+(d+1)}(q),(1))$,
and $\deg_q(\rho_{d+1})=\deg_q(\rho_d)+k(d+1)$ (\cf.~Corollary~\ref{0202}).
\end{exam}

\subsection{Definition of $\Lambda^d_{k,\ell}$}\label{0303}
Let $d,k,\ell$ be non-negative integers satisfying the following conditions:
\begin{itemize}
\item either $d=k=\ell=0$ or $\ell\geq 1$;

\item $k\geq d(d+1)/2$ and $k\equiv d(d+1)/2\pmod 2$;

\item $\ell\geq d$.
\end{itemize}
The above conditions are called the \emph{basic conditions} for the triple $(d,k,\ell)$.
For given $d,\ell$, we define
\begin{equation}\label{0305}
d'=\begin{cases}
0, & \text{if $\ell+d$ even and $d=0$};\\
d-1, & \text{if $\ell+d$ even and $d\neq 0$ };\\
d+1, & \text{if $\ell+d$ odd}.
\end{cases}
\end{equation}
Then
\[
\frac{1}{2}\biggl[\frac{1}{2}d'(d'+1)-\frac{1}{2}d(d+1)\biggr]=\begin{cases}
-\frac{1}{2}d, & \text{if $\ell+d$ is even};\\
\frac{1}{2}(d+1), & \text{if $\ell+d$ is odd}.
\end{cases}
\]

For a triple $(d,k,\ell)$ satisfying the above basic conditions,
we want to construct an $\ell$-admissible symbol $\Lambda^d_{k,\ell}\in\cals_{\rmU_k}$
such that $|{\rm def}(\Lambda^d_{k,\ell})|=d$ and $\deg_q(\Lambda^d_{k,\ell})$ is as small as possible.
Now the definition of $\Lambda^d_{k,\ell}$ is given recursively as follows:
\begin{itemize}
\item[(I)] $\Lambda^0_{0,0}=\binom{-}{-}$, i.e., $\Upsilon(\Lambda^0_{0,0})=\sqbinom{-}{-}$.

\item[(II)] If $k\geq\ell+d'(d'+1)/2$, then we define $\Lambda^d_{k,\ell}$ by
\begin{equation}\label{0319}
\Upsilon(\Lambda^d_{k,\ell})=\Upsilon(\Lambda_{k-\ell,\ell}^{d'})^\rmt\cup\begin{cases}
\sqbinom{(\ell-d)/2}{-}, & \text{if $\ell$ is even, $d$ is even};\\
\sqbinom{(\ell+d+1)/2}{-}, & \text{if $\ell$ is even, $d$ is odd};\\
\sqbinom{-}{(\ell+d+1)/2}, & \text{if $\ell$ is odd, $d$ is even};\\
\sqbinom{-}{(\ell-d)/2}, & \text{if $\ell$ is odd, $d$ is odd},
\end{cases}
\end{equation}
i.e., $\Lambda_{k,\ell}^d=\underline\theta(\Lambda_{k-\ell,\ell}^{d'})$.
In particular, we have
\begin{equation}\label{0310}
\deg_q(\Lambda_{k,\ell}^d)=\deg_q(\Lambda_{k-\ell,\ell}^{d'})+\ell(k-\ell)
\end{equation}
by (\ref{0302}). 
Note that if $\ell\geq d$, then $\ell\geq d'$ by (\ref{0305}).

\item[(III)] If $k<\ell+d'(d'+1)/2$,
then we define
\begin{equation}
\Lambda^d_{k,\ell}=\Lambda^d_{k,\ell-1}.
\end{equation}
Note that if $\ell\geq d$ and $\frac{1}{2}d(d+1)\leq k<\ell+d'(d'+1)/2$,
then $\ell>d$, and then $\Lambda^d_{k,\ell-1}$ is defined.
\end{itemize}

\begin{lem}
The symbol $\Lambda^d_{k,\ell}$ is defined for any triple $(d,k,\ell)$ satisfying the basic conditions.
Moreover, $d=|{\rm def}(\Lambda^d_{k,\ell})|$, ${\rm rk}_\rmU(\Lambda^d_{k,\ell})=k$,
and $\Lambda^d_{k,\ell}$ is $\ell$-admissible.
\end{lem}
\begin{proof}
First we show that $\Lambda^d_{k,\ell}$ is defined by induction on the sum $k+\ell$.
If $k+\ell=0$, then $d=k=\ell=0$ and $\Lambda^d_{k,\ell}$ is defined by (I).
Now we suppose that $k+\ell>0$, in particular, we have $\ell\geq 1$.
If $k<\ell+d'(d'+1)/2$, then by (III) the well-definedness of
$\Lambda^d_{k,\ell}$ is implied by induction hypothesis.
If $k\geq\ell+d'(d'+1)/2$,
then by (II), we see that $\Lambda^d_{k,\ell}$ is defined by induction hypothesis.

The equality $d=|{\rm def}(\Lambda^d_{k,\ell})|$ follows directly from the construction of
$\Upsilon^{-1}$ in (\ref{0204}).

Next we show that $\Lambda^d_{k,\ell}$ is $\ell$-admissible by induction on $k+\ell$.
Clearly, $\Lambda^0_{0,0}$ is $0$-admissible.
If $k\geq\ell+d'(d'+1)/2$ and $\Lambda^{d'}_{k-\ell,\ell}$ is $\ell$-admissible,
then $\Lambda^d_{k,\ell}$ is also $\ell$-admissible by (\ref{0319}) and (\ref{0409}).
If $k<\ell+d'(d'+1)/2$ and $\Lambda^d_{k,\ell-1}$ is $(\ell-1)$-admissible,
then $\Lambda^d_{k,\ell-1}$ is $\ell$-admissible,
and hence $\Lambda^d_{k,\ell}$ is also $\ell$-admissible.

Finally we show that ${\rm rk}_\rmU(\Lambda^d_{k,\ell})=k$ by induction on $k+\ell$.
Clearly, ${\rm rk}_\rmU(\Lambda^0_{0,0})=0$.
If $k<\ell+d'(d'+1)/2$ and ${\rm rk}_\rmU(\Lambda^d_{k,\ell-1})=k$,
then obviously, ${\rm rk}_\rmU(\Lambda^d_{k,\ell})=k$.
Suppose that $k\geq\ell+d'(d'+1)/2$ and ${\rm rk}_\rmU(\Lambda^{d'}_{k-\ell,\ell})=k-\ell$.
First suppose that $\ell$ and $d$ are both even.
Then by (\ref{0206}), (\ref{0319}) and (\ref{0305}), we have
\begin{align*}
{\rm rk}_\rmU(\Lambda^d_{k,\ell})
=2|\Upsilon(\Lambda^d_{k,\ell})|+\frac{1}{2}d(d+1)
&=2|\Upsilon(\Lambda^{d'}_{k-\ell,\ell})|+(\ell-d)+\frac{1}{2}d(d+1) \\
&=k-\ell-\frac{1}{2}d'(d'+1))+\ell-\frac{1}{2}d(d-1)
=k.
\end{align*}
The proof for other parities of $\ell$ and $d$ are similar.
\end{proof}

\begin{lem}
Suppose that $k-2\ell\geq d(d+1)/2$.
Then
\begin{equation}\label{0314}
\Upsilon(\Lambda^d_{k,\ell})=\Upsilon(\Lambda_{k-2\ell,\ell}^d)\cup\begin{cases}
\sqbinom{(\ell-d)/2}{(\ell+d)/2}, & \text{if $\ell$ is even, $d$ is even};\\
\sqbinom{(\ell+d+1)/2}{(\ell-d-1)/2}, & \text{if $\ell$ is even, $d$ is odd};\\
\sqbinom{(\ell-d-1)/2}{(\ell+d+1)/2}, & \text{if $\ell$ is odd, $d$ is even};\\
\sqbinom{(\ell+d)/2}{(\ell-d)/2}, & \text{if $\ell$ is odd, $d$ is odd}.
\end{cases}
\end{equation}
In particular, we have
\begin{equation}\label{0318}
\deg_q(\Lambda_{k,\ell}^d)=\deg_q(\Lambda_{k-2\ell,\ell}^d)+\ell(2k-3\ell).
\end{equation}
\end{lem}
\begin{proof}
First we claim: if $k-2\ell\geq d(d+1)/2$,
then $k-\ell\geq d'(d'+1)/2$.
This claim is trivial if $d'=0,d-1$.
So we assume that $d'=d+1$.
Now we have $\ell\geq d$ and $\ell+d$ is odd,
so we have $\ell\geq d+1$.
Therefore, we have
\[
k-\ell\geq\frac{1}{2}d(d+1)+\ell\geq\frac{1}{2}d(d+1)+(d+1)=\frac{1}{2}(d+1)(d+2)=\frac{1}{2}d'(d'+1).
\]
Hence, $\Lambda^{d'}_{k-\ell,\ell}$ is defined.
Note that $(d')'=d$ by (\ref{0305}).
Then (\ref{0314}) follows from (\ref{0319}) immediately.
Moreover,
\begin{align*}
\deg_q(\Lambda^d_{k,\ell})
=\deg_q(\Lambda^{d'}_{k-\ell,\ell})+\ell(k-\ell)
&=\deg_q(\Lambda^d_{k-2\ell,\ell})+\ell(k-2\ell)+\ell(k-\ell)  \\
&=\deg_q(\Lambda^d_{k-2\ell,\ell})+\ell(2k-3\ell).
\end{align*}

\end{proof}

\begin{lem}\label{0309}
Suppose that $k\leq \ell+d(d-1)/2$.
Then $\Lambda^d_{k,\ell}=\Lambda^d_{k,k-d(d-1)/2}$ and
\[
\Upsilon(\Lambda^d_{k,\ell})=\begin{cases}
\sqbinom{(k-d(d+1)/2)/2}{-}, & \text{if $d$ is even};\\
\sqbinom{-}{(k-d(d+1)/2)/2}, & \text{if $d$ is odd}.
\end{cases}
\]
\end{lem}
\begin{proof}
If $k<\ell+d(d-1)/2$, then $k<\ell+d'(d'+1)/2$ and by (III) we have
$\Lambda^d_{k,\ell}=\Lambda^d_{k,\ell-1}$.
So we replace $\ell$ by $\ell-1$ and repeat the same process until we reach $k=\ell+d(d-1)/2$,
i.e., we have $\Lambda^d_{k,\ell}=\Lambda^d_{k,k-d(d-1)/2}$.

If $d\neq 0$, then by (II) we have
\[
\Upsilon(\Lambda^d_{k,\ell})=\Upsilon\Bigl(\Lambda^d_{k,k-d(d-1)/2}\Bigr)=\begin{cases}
\Upsilon\Bigl(\Lambda^{d-1}_{d(d-1)/2,k-d(d-1)/2}\Bigr)\cup\sqbinom{(k-d(d+1)/2)/2}{-},
& \text{if $d$ is even};\\
\Upsilon\Bigl(\Lambda^{d-1}_{d(d-1)/2,k-d(d-1)/2}\Bigr)\cup\sqbinom{-}{(k-d(d+1)/2)/2},
& \text{if $d$ is odd}.
\end{cases}
\]
Moreover, clearly $\Upsilon\Bigl(\Lambda^{d-1}_{d(d-1)/2,k-d(d-1)/2}\Bigr)=\sqbinom{-}{-}$.
If $d=0$, the proof is similar.
\end{proof}

\begin{cor}\label{0320}
Suppose that $d\leq\ell$.
Then
\[
\Lambda^d_{d(d+1)/2,\ell}=\begin{cases}
\binom{-}{d-1,d-2,\ldots,0}, & \text{if $d$ is odd};\\
\binom{d-1,d-2,\ldots,0}{-}, & \text{if $d$ is even}.
\end{cases}
\]
In particular, we have
\[
\deg_q(\Lambda^d_{d(d+1)/2,\ell})=\frac{1}{24}(d-1)d(d+1)(3d+2).
\]
\end{cor}
\begin{proof}
By Lemma~\ref{0309}, we have $\Lambda^d_{d(d+1)/2,\ell}=\Lambda^d_{d(d+1)/2,d}$.
Now $k=d(d+1)/2$, i.e., $k-d(d+1)/2=0$.
We see that $\Upsilon(\Lambda^d_{d(d+1)/2,d})=\sqbinom{-}{-}$
and then the lemma is concluded by (\ref{0204}) and Corollary~\ref{0202}.
\end{proof}

\begin{exam}
\begin{enumerate}
\item
Suppose that $\ell=5$, $d=1$.
Then $(\ell+d)/2=3$, $(\ell-d)/2=2$, ${\rm def}(\Lambda^d_{k,\ell})=-1$.
We can check
\begin{itemize}
\item $\Upsilon(\Lambda^1_{1,5})
=\Upsilon(\Lambda^1_{1,1})
=\sqbinom{-}{-}\cup\Upsilon(\Lambda^0_{0,1})^\rmt
=\sqbinom{-}{-}\cup\Upsilon(\Lambda^0_{0,0})^\rmt
=\sqbinom{-}{-}$.

\item $\Upsilon(\Lambda^1_{3,5})
=\Upsilon(\Lambda^1_{3,3})
=\sqbinom{-}{1}\cup \Upsilon(\Lambda^0_{0,3})^\rmt
=\sqbinom{-}{1}$.

\item $\Upsilon(\Lambda^1_{5,5})
=\sqbinom{-}{2}\cup \Upsilon(\Lambda^0_{0,5})^\rmt
=\sqbinom{-}{2}$.

\item $\Upsilon(\Lambda^1_{7,5})
=\sqbinom{-}{2}\cup \Upsilon(\Lambda^0_{2,5})^\rmt$,
$\Upsilon(\Lambda^0_{2,5})
=\Upsilon(\Lambda^0_{2,2})
=\sqbinom{1}{-}\cup\Upsilon(\Lambda^0_{0,2})^\rmt
=\sqbinom{1}{-}$.
\end{itemize}
Then we can obtain the following table:
\[
\begin{tabular}{c|ccccccccc}
\toprule
$k$ & $1$ & $3$ & $5$ & $7$ & $9$ & $11$ & $13$ & $15$ & $17$ \\
\midrule
$\Upsilon(\Lambda^1_{k,5})$ & $\sqbinom{-}{-}$ & $\sqbinom{-}{1}$ & $\sqbinom{-}{2}$
& $\sqbinom{-}{2,1}$ & $\sqbinom{-}{2,2}$ & $\sqbinom{3}{2}$ & $\sqbinom{3}{2,1}$
& $\sqbinom{3}{2,2}$ & $\sqbinom{3}{2,2,1}$ \\
$\Lambda_{k,5}^1$ & $\binom{-}{0}$ & $\binom{-}{1}$ & $\binom{-}{2}$ & $\binom{0}{3,1}$
& $\binom{0}{3,2}$ & $\binom{4,0}{2}$ & $\binom{5,1,0}{3,1}$ & $\binom{5,1,0}{3,2}$ & $\binom{6,2,1,0}{4,3,1}$ \\
\bottomrule
\end{tabular}
\]
Note that $\Upsilon(\Lambda^1_{k+10,5})=\sqbinom{3}{2}\cup\Upsilon(\Lambda^1_{k,5})$
for $k\geq 1$.

\item
Suppose that $\ell=5$, $d=2$.
Then $(\ell-d-1)/2=1$, $(\ell+d+1)/2=4$, ${\rm def}(\Lambda^d_{k,\ell})=2$, and
we have the following table from the above recipe:
\[
\begin{tabular}{c|ccccccccc}
\toprule
$k$ & $3$ & $5$ & $7$ & $9$ & $11$ & $13$ & $15$ & $17$ & $19$ \\
\midrule
$\Upsilon(\Lambda^2_{k,5})$ & $\sqbinom{-}{-}$ & $\sqbinom{1}{-}$ & $\sqbinom{1,1}{-}$
& $\sqbinom{1,1,1}{-}$ & $\sqbinom{0}{4}$ & $\sqbinom{1}{4}$
& $\sqbinom{1,1}{4}$ & $\sqbinom{1,1,1}{4}$ & $\sqbinom{1,1,1,1}{4}$ \\
$\Lambda_{k,5}^2$ & $\binom{1,0}{-}$ & $\binom{2,0}{-}$ & $\binom{2,1}{-}$ & $\binom{3,2,1}{0}$
& $\binom{2,1,0}{4}$ & $\binom{3,1,0}{4}$ & $\binom{3,2,0}{4}$ & $\binom{3,2,1}{4}$
& $\binom{4,3,2,1}{5,0}$ \\
\bottomrule
\end{tabular}
\]
Note that $\Upsilon(\Lambda^2_{k+10,5})=\sqbinom{1}{4}\cup\Upsilon(\Lambda^2_{k,5})$
for $k\geq 3$.
\end{enumerate}
\end{exam}

\begin{exam}
\begin{enumerate}
\item Suppose that $\ell=6$, $d=3$.
Then $(\ell+d+1)/2=5$, $(\ell-d-1)/2=1$,
${\rm def}(\Lambda^d_{k,\ell})=-3$, and we have the following table:
\[
\begin{tabular}{c|ccccccccc}
\toprule
$k$ & $6$ & $8$ & $10$ & $12$ & $14$ & $16$ & $18$ & $20$ & $22$ \\
\midrule
$\Upsilon(\Lambda^3_{k,6})$ & $\sqbinom{-}{-}$ & $\sqbinom{-}{1}$ & $\sqbinom{-}{1,1}$
& $\sqbinom{-}{1,1,1}$ & $\sqbinom{-}{1,1,1,1}$ & $\sqbinom{5}{-}$ & $\sqbinom{5}{1}$
& $\sqbinom{5}{1,1}$ & $\sqbinom{5}{1,1,1}$ \\
$\Lambda_{k,6}^3$ & $\binom{-}{2,1,0}$ & $\binom{-}{3,1,0}$ & $\binom{-}{3,2,0}$ & $\binom{-}{3,2,1}$
& $\binom{0}{4,3,2,1}$ & $\binom{5}{3,2,1,0}$ & $\binom{5}{4,2,1,0}$ & $\binom{5}{4,3,1,0}$
& $\binom{5}{4,3,2,0}$ \\
\bottomrule
\end{tabular}
\]
Note that $\Upsilon(\Lambda^3_{k+12,\ell})=\sqbinom{5}{1}\cup\Upsilon(\Lambda^3_{k,\ell})$
for $k\geq 6$.

\item Suppose that $\ell=6$, $d=4$.
Then $(\ell-d)/2=1$, $(\ell+d)/2=5$,
${\rm def}(\Lambda^d_{k,\ell})=4$, and we have the following table:
\[
\begin{tabular}{c|ccccccccc}
\toprule
$k$ & $10$ & $12$ & $14$ & $16$ & $18$ & $20$ & $22$ & $24$ \\
\midrule
$\Upsilon(\Lambda^4_{k,6})$ & $\sqbinom{-}{-}$ & $\sqbinom{1}{-}$ & $\sqbinom{1,1}{-}$
& $\sqbinom{1,1,1}{-}$ & $\sqbinom{1,1,1,1}{-}$ & $\sqbinom{1,1,1,1,1}{-}$ & $\sqbinom{1}{5}$
& $\sqbinom{1,1}{5}$ \\
$\Lambda_{k,6}^4$ & $\binom{3,2,1,0}{-}$ & $\binom{4,2,1,0}{-}$ & $\binom{4,3,1,0}{-}$ & $\binom{4,3,2,0}{-}$
& $\binom{4,3,2,1}{-}$ & $\binom{5,4,3,2,1}{0}$ & $\binom{5,3,2,1,0}{5}$ & $\binom{5,4,2,1,0}{5}$ \\
\bottomrule
\end{tabular}
\]
Note that $\Upsilon(\Lambda^4_{k+12,\ell})=\sqbinom{1}{5}\cup\Upsilon(\Lambda^4_{k,\ell})$
for $k\geq 10$.
\end{enumerate}
From the above two tables, we can also see that
$\Upsilon(\Lambda^4_{k+6,6})=\sqbinom{1}{-}\cup\Upsilon(\Lambda^3_{k,6})^\rmt$ for $k\geq 6$;
and $\Upsilon(\Lambda^3_{k+6,6})=\sqbinom{-}{5}\cup\Upsilon(\Lambda^4_{k,6})^\rmt$ for $k\geq 10$.
\end{exam}

\subsection{Minimality of $\deg_q(\Lambda^d_{k,\ell})$}

\begin{prop}\label{0316}
Fix non-negative integers $d,k$ such that $d(d+1)/2\leq k$ and $k-d(d+1)/2$ is even.
Let $\ell$ be a positive integer such that $\ell\geq d$.
Then
\[
\deg_q(\Lambda_{k,\ell}^d)
=\min\{\,\deg_q(\Lambda)\mid \Lambda\in\cals_{\rmU_k},\ |{\rm def}(\Lambda)|=d,\ \Lambda\text{ is $\ell$-admissible}\,\}.
\]
\end{prop}
\begin{proof}
Let $\Lambda\in\cals_{\rmU_k}$ be $\ell$-admissible and satify $|{\rm def}(\Lambda)|=d$.
Our goal is to show that $\deg_q(\Lambda^d_{k,\ell})\leq\deg_q(\Lambda)$.

\begin{enumerate}
\item First suppose that $k<\ell+d'(d'+1)/2$.

\begin{enumerate}
\item Suppose that $k<\ell+d(d-1)/2$.
First suppose that $\ell$ and $d$ are even.
By Lemma~\ref{0309}, we have
$\Upsilon(\Lambda^d_{k,\ell})=\sqbinom{(k-d(d+1)/2)/2}{-}$.
Write
$\Lambda=\binom{a_1,\ldots,a_{m_2+d}}{b_1,\ldots,b_{m_2}}$ and
$\Upsilon(\Lambda)=\sqbinom{\mu_1,\ldots,\mu_{m_2+d}}{\nu_1,\ldots,\nu_{m_2}}$.
Now $|\Upsilon(\Lambda)|=(k-d(d+1)/2)/2<(\ell-d)/2$, so we have
$\mu_1,\nu_1\leq (k-d(d+1)/2)/2$.
Now
\[
2\Bigl[\frac{1}{2}\Bigl(k-\frac{1}{2}d(d+1)\Bigr)+(m_2+d-1)\Bigr]+1
>2(\nu_1+(m_2-1)).
\]
This means that if $\mu_1<(k-d(d+1)/2)/2$,
then by Lemma~\ref{0205} we have $\deg_q(\Lambda^d_{k,\ell})<\deg_q(\Lambda)$.
The proof for $\ell,d$ of other parities is similar.

\item Suppose that $\ell+d(d-1)/2\leq k<\ell+d'(d'+1)/2$.
This case can happen
only if $d'=d+1$, i.e., if $\ell+d$ is odd.
Suppose that $\ell$ is odd and $d$ is even.
By (III) and (II), we have
$\Upsilon(\Lambda^d_{k,\ell})
=\Upsilon(\Lambda^d_{k,\ell-1})
=\Upsilon(\Lambda^{d-1}_{k-\ell+1,\ell-1})^\rmt\cup\sqbinom{(\ell-1-d)/2}{-}$,
and
\[
\deg_q(\Lambda^d_{k,\ell})=\deg_q(\Lambda^{d-1}_{k-\ell+1,\ell-1})+(\ell-1)(k-\ell+1).
\]
Write
$\Lambda=\binom{a_1,\ldots,a_{m_2+d}}{b_1,\ldots,b_{m_2}}$ and
$\Upsilon(\Lambda)=\sqbinom{\mu_1,\ldots,\mu_{m_2+d}}{\nu_1,\ldots,\nu_{m_2}}$.
Note that now $\mu_1\leq (\ell-1-d)/2$ and
$\nu_1\leq (\ell+1+d)/2$.
In fact, $\nu_1\leq (k-d(d+1)/2)/2<(\ell+1+d)/2$, i.e.,
$\nu_1\leq(\ell-1+d)/2$.
Now
\[
2\Big[\frac{1}{2}(\ell-1-d)+(m_2+d-1)\Bigr]+1
>2(\nu_1+(m_2-1)).
\]
This means that if $\mu_1<(\ell-1-d)/2$,
then by Lemma~\ref{0205} there exists
$\Lambda'\in\cals_{\rmU_k}$ such that $|{\rm def}(\Lambda')|=d$ and
$\Upsilon(\Lambda')=\sqbinom{(\ell-1-d)/2,\mu'_2,\ldots,\mu'_{m'_2+d}}{\nu'_1,\ldots,\nu'_{m'_2}}$
such that $\deg_q(\Lambda')\leq\deg_q(\Lambda)$.
Therefore we may assume that $\mu_1=(\ell-1-d)/2$.
Then we have $\Upsilon(\Lambda)=\Upsilon(\Lambda'')^\rmt\cup\sqbinom{(\ell-1-d)/2}{-}$
for some $\Lambda''\in\cals_{\rmU_{k-\ell+1}}$ and $|{\rm def}(\Lambda'')|=d-1$.
Moreover, we have
\[
\deg_q(\Lambda)=\deg_q(\Lambda'')+(\ell-1)(k-\ell+1).
\]
Therefore the comparison of $\deg_q(\Lambda^d_{k,\ell})$ and $\deg_q(\Lambda)$
can be reduced to the comparison of $\deg_q(\Lambda^{d-1}_{k-\ell+1,\ell-1})$ and $\deg_q(\Lambda'')$.
By repeating the same process (with $k$ replaced by $k-\ell+1$),
we can reduce the situation to the case considered in (a).

The proof for the case that $\ell$ is even and $d$ is odd is similar.
\end{enumerate}

\item Suppose that $k\geq\ell+d'(d'+1)/2$.
First suppose that $\ell$ and $d$ are even.
Now ${\rm def}(\Lambda)=d\geq 0$, $d'=d-1$, and
$|\Upsilon(\Lambda)|=(k-d(d+1)/2)/2\geq (\ell-d)/2$.
We write
$\Lambda=\binom{a_1,\ldots,a_{m_2+d}}{b_1,\ldots,b_{m_2}}$ and
$\Upsilon(\Lambda)=\sqbinom{\mu_1,\ldots,\mu_{m_2+d}}{\nu_1,\ldots,\nu_{m_2}}$.
Because $\Lambda$ is $\ell$-admissible, we have $\mu_1\leq\frac{1}{2}(\ell-d)$ and $\nu_1\leq\frac{1}{2}(\ell+d)$.
Now
\begin{align*}
2\Bigl[\frac{1}{2}(\ell-d)+(m_2+d-1)\Bigr]+1
>2\Bigl[\frac{1}{2}(\ell+d)+(m_2-1)\Bigr]
\geq 2(\nu_1+(m_2-1)).
\end{align*}
This means that if $\mu_1<\frac{1}{2}(\ell-d)$,
then by Lemma~\ref{0205} there exists
$\Lambda'\in\cals_{\rmU_k}$ such that $|{\rm def}(\Lambda')|=d$ and
$\Upsilon(\Lambda')=\sqbinom{(\ell-d)/2,\mu'_2,\ldots,\mu'_{m'_2+d}}{\nu'_1,\ldots,\nu'_{m'_2}}$
such that $\deg_q(\Lambda')\leq\deg_q(\Lambda)$.
Therefore we may assume that $\mu_1=(\ell-d)/2$.
Then we have $\Upsilon(\Lambda)=\Upsilon(\Lambda'')\cup\sqbinom{(\ell-d)/2}{-}$
for some $\Lambda''\in\cals_{\rmU_{k-\ell}}$ and $|{\rm def}(\Lambda'')|=d'$.
Moreover, we have $\deg_q(\Lambda)=\deg_q(\Lambda'')+\ell(k-\ell)$.
Therefore by (\ref{0310}) the comparison of $\deg_q(\Lambda^d_{k,\ell})$ and $\deg_q(\Lambda)$
can be reduced to the comparison of $\deg_q(\Lambda^{d'}_{k-\ell,\ell})$ and $\deg_q(\Lambda'')$.
By repeating the same process (with $k$ replaced by $k-\ell$),
we can reduce the situation to the case considered in (1).
The proof for $\ell,d$ of other parities is similar.
\end{enumerate}
\end{proof}

\begin{cor}\label{0312}
Suppose that $\ell'\geq\ell$.
Then $\deg_q(\Lambda^d_{k,\ell})\geq\deg_q(\Lambda^d_{k,\ell'})$.
\end{cor}
\begin{proof}
Because $\ell'\geq\ell$, we see that $\Lambda^d_{k,\ell}$ is also $\ell'$-admissible.
Then the corollary follows from Lemma~\ref{0316} immediately.
\end{proof}

%% file: sect04.tex
\section{Character Degree Bounds of Unipotent Characters}

\subsection{Degree in $q$ of $\Lambda^d_{k,\ell}$, I}

\begin{lem}\label{0307}
Let $k$ be a non-negative even integer, and let $\ell$ be a positive integer.
Suppose that $k'$ is a non-negative integer such that $k'\equiv k\pmod{\ell}$.
Then
\[
\deg_q(\Lambda^0_{k,\ell})=\deg_q(\Lambda^{d'}_{k',\ell})+\frac{1}{2}(k-k')(k-\ell+k')
\]
where $d'=0$ if $k'$ is even; and $d'=1$ if $k'$ is odd.
In particular,
\[
\deg_q(\Lambda^0_{k,\ell})=\frac{1}{2}(k-k_0)(k-\ell+k_0).
\]
where $k_0\equiv k\pmod{\ell}$ and $0\leq k_0<\ell$.
\end{lem}
\begin{proof}
By (\ref{0310}), if $k\geq\ell+\frac{1}{2}d'(d'+1)$,
we have
\[
\deg_q(\Lambda_{k,\ell}^0)=\deg_q(\Lambda_{k-\ell,\ell}^{d'})+\ell(k-\ell)
\]
where $d'=0$ if $k-\ell$ is even; and $d'=1$ if $k-\ell$ is odd.
Then the first identity is obtained by taking a summation.

Taking $k'=k_0$, we have
\[
\deg_q(\Lambda^0_{k,\ell})=\deg_q(\Lambda^{d'}_{k_0,\ell})+\frac{1}{2}(k-k_0)(k-\ell+k_0).
\]
\begin{enumerate}
\item Suppose that $k_0$ is even.
Then $d'=0$ and $\Upsilon(\Lambda^0_{k_0,\ell})=\sqbinom{\frac{1}{2}k_0}{-}$ by Lemma~\ref{0309}.
Then $\Lambda^{d'}_{k_0,\ell}=\binom{\frac{1}{2}k_0}{0}$ and
$X_{\Lambda^{d'}_{k_0,\ell}}=\{k_0+1,0\}$ by (\ref{0404}).
Hence $\deg_q(\Lambda^{d'}_{k_0,\ell})=0$ by (ii) of Lemma~\ref{0207}.

\item Suppose that $k_0$ is odd.
Then $d'=1$, and $\Upsilon(\Lambda^1_{k_0,\ell})=\sqbinom{-}{\frac{1}{2}(k_0-1)}$.
Then $\Lambda^{d'}_{k_0,\ell}=\binom{-}{\frac{1}{2}(k_0-1)}$ and
$X_{\Lambda^{d'}_{k_0,\ell}}=\{k_0\}$,
and hence $\deg_q(\Lambda^{d'}_{k_0,\ell})=0$.
\end{enumerate}
Therefore the second identity follows.
\end{proof}

\begin{lem}\label{0406}
Let $k$ be an even integer, and let $\ell$ be a positive integer.
Suppose that $6\leq k<\ell+3$.
Then $\deg_q(\Lambda_{k,\ell}^0)\leq\deg_q(\Lambda_{k,\ell}^3)$.
\end{lem}
\begin{proof}
Now $k<\ell+3$, by Lemma~\ref{0309} we have $\Lambda_{k,\ell}^3=\Lambda^3_{k,k-3}$,
and then by (\ref{0310}) we have
\begin{align*}
\deg_q(\Lambda_{k,\ell}^3)
=\deg_q(\Lambda^3_{k,k-3})
&=\deg_q(\Lambda^2_{3,k-3})+3(k-3) \\
&=\deg_q(\Lambda^2_{3,2})+3(k-3)
=2+3(k-3).
\end{align*}
Note that $\deg_q(\Lambda^2_{3,2})=2$ by Corollary~\ref{0320}.
By Lemma~\ref{0307}, we have $\deg_q(\Lambda^0_{k,\ell})=\frac{1}{2}(k-k_0)(k-\ell+k_0)$
where $k_0\equiv k\pmod \ell$ and $0\leq k_0<\ell$.
Note that $\ell\geq 3$.
\begin{enumerate}
\item If $6\leq k<\ell$, then $k=k_0$ and $\deg_q(\Lambda^0_{k,\ell})=0$.

\item If $k=\ell$, then $k_0=0$ and $\deg_q(\Lambda^0_{k,\ell})=0$.

\item If $k=\ell+1$, then $k_0=1$ and $\deg_q(\Lambda^0_{k,\ell})=(k-1)/2\cdot 2=k-1$.

\item If $k=\ell+2$, then $k_0=2$ and $\deg_q(\Lambda^0_{k,\ell})=(k-2)/2\cdot 4=2(k-2)$.
\end{enumerate}
Because now $k\geq 6$, we conclude that
\[
\deg_q(\Lambda^0_{k,\ell})=\frac{1}{2}(k-k_0)(k-\ell+k_0)\leq 2+3(k-3)=\deg_q(\Lambda^3_{k,\ell})
\]
for each case above.
\end{proof}

\begin{lem}\label{0417}
Let $k$ be an odd integer and $k\geq 3$;
$\ell$ a positive integer and $\ell\geq 2$;
$k_0\equiv k\pmod{\ell}$ and $0\leq k_0<\ell$.
Then
\[
\min\{\deg_q(\Lambda^1_{k,\ell}),\deg_q(\Lambda^2_{k,\ell})\}=\frac{1}{2}(k-k_0)(k-\ell+k_0).
\]
\end{lem}
\begin{proof}
By (\ref{0310}), if $k-\ell\geq\frac{1}{2}d_i'(d_i'+1)$, for $i=1,2$, we have
\[
\deg_q(\Lambda_{k,\ell}^{d_i})=\deg_q(\Lambda_{k-\ell,\ell}^{d'_i})+\ell(k-\ell)
\]
where $d'_i=d_i+1$ if $\ell+d_i$ is odd; and $d'_i=d_i-1$ if $\ell+d_i$ is even.
Therefore,
\[
\min\{\deg_q(\Lambda^1_{k,\ell}),\deg_q(\Lambda^2_{k,\ell})\}
=\min\{\deg_q(\Lambda^{d_1'}_{k-\ell,\ell}),\deg_q(\Lambda^{d_2'}_{k-\ell,\ell})\}+\ell(k-\ell)
\]
where $\{d_1',d_2'\}=\{1,2\}$ if $k-\ell$ is odd; $\{d_1',d_2'\}=\{0,3\}$ if $k-\ell$ is even.
Therefore it is sufficient to prove the identity:
\begin{equation}\label{0313}
\min\{\deg_q(\Lambda^{d_1'}_{k,\ell}),\deg_q(\Lambda^{d_2'}_{k,\ell})\}
=\frac{1}{2}(k-k_0)(k-\ell+k_0)
\end{equation}
for the following situations:
\begin{itemize}
\item $6\leq k<\ell+3$ and $k$ is even, $\ell$ is odd; or

\item $3\leq k<\ell+3$ and $k$ is odd, $\ell$ is even; or

\item $3\leq k<\ell+6$ and $k$ is odd, $\ell$ is odd.
\end{itemize}

\begin{enumerate}
\item Suppose that $6\leq k<\ell+3$, $k$ is even and $\ell$ is odd.
Then $\{d_1',d_2'\}=\{0,3\}$, and by Lemma~\ref{0406} and Lemma~\ref{0307}, we have
\[
\min\{\deg_q(\Lambda^{d_1'}_{k,\ell}),\deg_q(\Lambda^{d_2'}_{k,\ell})\}
=\deg_q(\Lambda^0_{k,\ell})=\frac{1}{2}(k-k_0)(k-\ell+k_0).
\]

\item Suppose that $3\leq k<\ell+3$, $k$ is odd and $\ell$ is even.
Then $\{d_1',d_2'\}=\{1,2\}$.
\begin{enumerate}
\item Suppose that $3\leq k<\ell$.
Now $k=k_0$ and $\frac{1}{2}(k-k_0)(k-\ell+k_0)=0$.
Moreover, $\Upsilon(\Lambda_{k,\ell}^1)=\sqbinom{-}{(k-1)/2}$ by Lemma~\ref{0309},
and hence $\deg_q(\Lambda_{k,\ell}^1)=0$.

\item Suppose that $k=\ell+1$.
Then $k_0=1$, and $(k-k_0)(k-\ell+k_0)/2=k-1$.
Now $\Lambda_{k,\ell}^1=\Lambda_{k,\ell-1}^1$ by (III), and
$\deg_q(\Lambda_{k,\ell}^1)=\deg_q(\Lambda_{k,\ell-1}^1)=\deg_q(\Lambda^0_{2,\ell-1})+2(k-2)\geq 2(k-2)$.
Moreover, $\deg_q(\Lambda_{k,\ell}^2)=\deg_q(\Lambda_{k-\ell,\ell}^1)+\ell(k-\ell)=k-1$.

\end{enumerate}

\item Suppose that $3\leq k<\ell+6$, $k$ is odd, $\ell$ is odd.
Then $\{d_1',d_2'\}=\{1,2\}$ and $\ell\geq 3$.

\begin{enumerate}
\item Suppose that $3\leq k<\ell$.
This is the same as in (2.a).

\item Suppose that $k=\ell$.
Then $k_0=0$, and $(k-k_0)(k-\ell+k_0)/2=0$.
Again, $\Upsilon(\Lambda_{k,\ell}^1)=\sqbinom{-}{\frac{1}{2}(k-1)}$ and
$\deg_q(\Lambda_{k,\ell}^1)=0$.

\item Suppose that $k=\ell+2$.
Now $k_0=2$ and $(k-k_0)(k-\ell+k_0)/2=2(k-2)$.
Now $\deg_q(\Lambda_{k,\ell}^1)=\deg_q(\Lambda_{k-\ell,\ell}^0)+\ell(k-\ell)=2(k-2)$,
and
$\deg_q(\Lambda_{k,\ell}^2)=\deg_q(\Lambda_{k,\ell-1}^2)=\deg_q(\Lambda^1_{3,\ell-1})+3(k-3)\geq 3(k-3)$.
Note that $\ell\geq 3$ and $k$ is odd, so $k\geq 5$.
Then $3(k-3)\geq 2(k-2)$.

\item Suppose that $k=\ell+4$.

\begin{itemize}
\item Suppose that $k=7$ and $\ell=3$.
Then $k_0=1$, $(k-k_0)(k-\ell+k_0)/2=(7-1)(7-3+1)/2=15$.
Now $\deg_q(\Lambda_{k,\ell}^1)=\deg_q(\Lambda_{k-2\ell,\ell}^1)+\ell(2k-3\ell)=15$,
and
$\deg_q(\Lambda^2_{k,\ell})=\deg_q(\Lambda^2_{k,\ell-1})
=\deg_q(\Lambda_{k-2(\ell-1),(\ell-1)}^2)+(\ell-1)(2k-3(\ell-1))
=\deg_q(\Lambda^2_{3,2}+2\cdot 8)
=18$.

\item Suppose that $(k,\ell)\neq(7,3)$.
Then $\ell\geq 5$, $k_0=4$ and $(k-k_0)(k-\ell+k_0)/2=4(k-4)$.
Now $\deg_q(\Lambda_{k,\ell}^1)=\deg_q(\Lambda_{k-\ell,\ell}^0)+\ell(k-\ell)=4(k-4)$,
and
$\deg_q(\Lambda_{k,\ell}^2)=\deg_q(\Lambda_{k,\ell-1}^2)=\deg_q(\Lambda^1_{5,\ell-1})+5(k-5)\geq 5(k-5)$.
Note that now $k\geq 9$, and so $5(k-5)\geq 4(k-4)$.
\end{itemize}
\end{enumerate}
\end{enumerate}
For all cases, we check that (\ref{0313}) is concluded.
\end{proof}

\begin{cor}\label{0410}
Let $k$ be an even integer and $k\geq 6$, and let $\ell$ be an odd integer and $\ell\geq 3$.
Then $\deg_q(\Lambda^0_{k,\ell})\leq\deg_q(\Lambda^3_{k,\ell})$.
\end{cor}
\begin{proof}
Note that now $\ell$ is odd, by (\ref{0305}), (\ref{0310}) and Lemma~\ref{0417} we have
\begin{align*}
\min\{\deg_q(\Lambda^0_{k,\ell}),\deg_q(\Lambda^3_{k,\ell})\}+\ell k
&= \min\{\deg_q(\Lambda^1_{k+\ell,\ell}),\deg_q(\Lambda^2_{k+\ell,\ell})\} \\
&= \frac{1}{2}(k+\ell-k_0)(k+k_0) \\
&= \deg_q(\Lambda^0_{k+\ell,\ell}))
= \deg_q(\Lambda^0_{k,\ell}))+\ell k.
\end{align*}
Then the lemma is proved.
\end{proof}

\begin{cor}\label{0411}
Let $k$ be an odd integer and $k\geq 3$, and let $\ell$ be an odd integer and $\ell\geq 3$.
Then $\deg_q(\Lambda^1_{k,\ell})\leq\deg_q(\Lambda^2_{k,\ell})$.
\end{cor}
\begin{proof}
Now $\ell$ is odd, by (\ref{0305}), (\ref{0310}) we have
\begin{align*}
\deg_q(\Lambda^1_{k,\ell})+\ell k &= \deg_q(\Lambda^0_{k+\ell,\ell}), \\
\deg_q(\Lambda^2_{k,\ell})+\ell k &= \deg_q(\Lambda^3_{k+\ell,\ell}).
\end{align*}
Then the lemma follows from Corollary~\ref{0410} immediately.
\end{proof}

\begin{rem}
Corollary~\ref{0410} is still true if $\ell$ is even.
A proof will be in the next subsection.
However, Corollary~\ref{0411} is false if $\ell$ is even.
For example, $\deg_q(\Lambda^1_{3,2})=3>\deg_q(\Lambda^2_{3,2})=2$.
\end{rem}

\subsection{Degree in $q$ of $\Lambda^d_{k,\ell}$, II}

\begin{lem}\label{0405}
Suppose that $k=d(d+1)/2$ and $d\equiv 0,3\pmod 4$.
Then $\deg_q(\Lambda^0_{k,\ell})\leq\deg_q(\Lambda^d_{k,\ell})$.
\end{lem}
\begin{proof}
Note that $d\equiv 0,3\pmod 4$, so $k$ is even.
The lemma is trivial if $d=0$,
so now we assume that $d\geq 3$.
Note that $\ell\geq d$.
By Corollary~\ref{0320} we have
\[
\deg_q(\Lambda^d_{k,\ell})
=\frac{1}{24}(d-1)d(d+1)(3d+2).
\]
By Corollary~\ref{0312}, and Lemma~\ref{0307} we know that
\[
\deg_q(\Lambda^0_{k,\ell})
\leq\deg_q(\Lambda^0_{k,d})
=\frac{1}{2}(k-k_0)(k-d+k_0)
\]
where $k_0\equiv k\pmod d$ and $0\leq k_0<d$.
Because $k=d(d+1)/2$, we see that $k_0=0$ if $d$ is odd, $k_0=d/2$ if $d$ is even.
Therefore,
\[
\deg_q(\Lambda^0_{k,\ell})\leq\begin{cases}
\frac{1}{8}(d^4-d^2), & \text{if $d$ is odd};\\
\frac{1}{8}d^4, & \text{if $d$ is even}.
\end{cases}
\]
Now
\[
\frac{1}{24}(d-1)d(d+1)(3d+2)-\frac{1}{8}d^4
=\frac{1}{24}(d^2-3d-2)\geq 0
\]
because now $d\geq 3$.
Hence the lemma is concluded.
\end{proof}

\begin{lem}\label{0413}
Suppose that $k=d(d+1)/2$ and $d\equiv 1,2\pmod 4$.
Then
\[
\min\{\deg_q(\Lambda^1_{k,\ell}),\deg_q(\Lambda^2_{k,\ell})\}\leq\deg_q(\Lambda^d_{k,\ell}).
\]
\end{lem}
\begin{proof}
The proof is the same as that of Lemma~\ref{0405}.
\end{proof}

\begin{lem}\label{0414}
Suppose that $d\equiv 0,3\pmod 4$, $k$ is even and $k<\ell+d(d-1)/2$.
Then $\deg_q(\Lambda_{k,\ell}^0)\leq\deg_q(\Lambda_{k,\ell}^d)$.
\end{lem}
\begin{proof}
There is nothing to prove if $d=0$.
So we assume that $d\geq 3$.
By Lemma~\ref{0309} we know that
$\Lambda^d_{k,\ell}=\Lambda^d_{k,k-d(d-1)/2}$, and
\begin{align*}
\deg_q(\Lambda^d_{k,\ell})
&= \deg_q\Bigl(\Lambda^{d-1}_{d(d-1)/2,k-d(d-1)/2}\Bigr)+\frac{1}{2}d(d-1)\biggl[k-\frac{1}{2}d(d-1)\biggr]. \\
\end{align*}

On the other hand, by Corollary~\ref{0312}, we have
\begin{align*}
\deg_q(\Lambda^0_{k,\ell})
&\leq \deg_q(\Lambda^0_{k,k-d(d-1)/2}) \\
&= \deg_q\Bigl(\Lambda^{d'}_{d(d-1)/2,k-d(d-1)/2}\Bigr)+\frac{1}{2}d(d-1)\biggl[k-\frac{1}{2}d(d-1)\biggr] \\
\end{align*}
where $d'=0$ if $d(d-1)/2$ is even (i.e., if $d\equiv 0\pmod 4$);
$d'=1$ if $d(d-1)/2$ is odd (i.e., if $d\equiv 3\pmod 4$).
\begin{enumerate}
\item Suppose that $d\equiv 0\pmod 4$.
Then $d'=0$ and $d-1\equiv 3\pmod 4$.
Therefore,
\[
\deg_q\Bigl(\Lambda^{d'}_{d(d-1)/2,k-d(d-1)/2}\Bigr)
\leq \deg_q\Bigl(\Lambda^{d-1}_{d(d-1)/2,k-d(d-1)/2}\Bigr)
\]
by Lemma~\ref{0405}.

\item Suppose that $d\equiv 3\pmod 4$.
Then $d'=1$, $d-1\equiv 2\pmod 4$ and $k-d(d-1)/2$ is odd.
Therefore,
\begin{align*}
\deg_q\Bigl(\Lambda^{d'}_{d(d-1)/2,k-d(d-1)/2}\Bigr)
&= \min\Bigl\{\deg_q\Bigl(\Lambda^1_{d(d-1)/2,k-d(d-1)/2}\Bigr),
\deg_q\Bigl(\Lambda^2_{d(d-1)/2,k-d(d-1)/2}\Bigr)\Bigr\} \\
&\leq \deg_q\Bigl(\Lambda^{d-1}_{d(d-1)/2,k-d(d-1)/2}\Bigr)
\end{align*}
by Corollary~\ref{0411} and Lemma~\ref{0413}.
\end{enumerate}
Hence the lemma is proved.
\end{proof}

\begin{lem}\label{0415}
Suppose that $d\equiv 1,2\pmod 4$, $k$ is odd and $k<\ell+d(d-1)/2$.
Then
\[
\min\{\deg_q(\Lambda^1_{k,\ell}),\deg_q(\Lambda^2_{k,\ell})\}\leq\deg_q(\Lambda^d_{k,\ell}).
\]
\end{lem}
\begin{proof}
As in the proof of Lemma~\ref{0414}, we have
\[
\deg_q(\Lambda^d_{k,\ell})
= \deg_q\Bigl(\Lambda^{d-1}_{d(d-1)/2,k-d(d-1)/2}\Bigr)+\frac{1}{2}d(d-1)\biggl[k-\frac{1}{2}d(d-1)\biggr]
\]
and
\begin{multline*}
\min\{\deg_q(\Lambda^1_{k,\ell}),\deg_q(\Lambda^2_{k,\ell})\} \\
\leq \min\Bigl\{\deg_q\Bigl(\Lambda^{d_1'}_{d(d-1)/2,k-d(d-1)/2}\Bigr),
\deg_q\Bigl(\Lambda^{d_2'}_{d(d-1)/2,k-d(d-1)/2}\Bigr)\Bigr\} \\
+ \frac{1}{2}d(d-1)\biggl[k-\frac{1}{2}d(d-1)\biggr]
\end{multline*}
where $\{d_1',d_2'\}=\{0,3\}$ if $d(d-1)/2$ is even (i.e., if $d\equiv 1\pmod 4$);
$\{d_1',d_2'\}=\{1,2\}$ if $d(d-1)/2$ is odd (i.e., if $d\equiv 2\pmod 4$).

\begin{enumerate}
\item Suppose that $d\equiv 1\pmod 4$.
Then $\{d_1',d_2'\}=\{0,3\}$ and $d-1\equiv 0\pmod 4$.
Therefore,
\begin{align*}
\min\Bigl\{\deg_q\Bigl(\Lambda^{d_1'}_{d(d-1)/2,k-d(d-1)/2}\Bigr),
\deg_q\Bigl(\Lambda^{d_2'}_{d(d-1)/2,k-d(d-1)/2}\Bigr)\Bigr\}
&=\deg_q\Bigl(\Lambda^0_{d(d-1)/2,k-d(d-1)/2}\Bigr) \\
&\leq \deg_q\Bigl(\Lambda^{d-1}_{d(d-1)/2,k-d(d-1)/2}\Bigr)
\end{align*}
by Lemma~\ref{0405}.

\item Suppose that $d\equiv 2\pmod 4$.
Then $\{d_1',d_2'\}=\{1,2\}$ and $d-1\equiv 1\pmod 4$.
Therefore,
\begin{align*}
\min\Bigl\{\deg_q\Bigl(\Lambda^{d_1'}_{d(d-1)/2,k-d(d-1)/2}\Bigr),
\deg_q\Bigl(\Lambda^{d_2'}_{d(d-1)/2,k-d(d-1)/2}\Bigr)\Bigr\}
\leq \deg_q\Bigl(\Lambda^{d-1}_{d(d-1)/2,k-d(d-1)/2}\Bigr)
\end{align*}
by Lemma~\ref{0413}.
\end{enumerate}
Hence the lemma is proved.
\end{proof}

\begin{lem}\label{0416}
Suppose that $d\equiv 0,3\pmod 4$.
Then $\deg_q(\Lambda^0_{k,\ell})\leq\deg_q(\Lambda^d_{k,\ell})$.
\end{lem}
\begin{proof}
There is nothing to prove if $d=0$,
so we assume that $d\geq 3$.
Now if $k\geq 2\ell+\frac{1}{2}d(d+1)$,
then we have
\begin{align*}
\deg_q(\Lambda^0_{k,\ell})
&= \deg_q(\Lambda^0_{k-2\ell,\ell})+\ell(2k-3\ell) \\
\deg_q(\Lambda^d_{k,\ell})
&= \deg_q(\Lambda^d_{k-2\ell,\ell})+\ell(2k-3\ell)
\end{align*}
by (\ref{0318}).
If $\ell+d(d-1)/2\leq k<2\ell+d(d+1)/2$,
by (\ref{0310}) we have the following situations:
\begin{enumerate}
\item  Suppose that $\ell$ is odd and $d\equiv 3\pmod 4$.
We have
\begin{align*}
\deg_q(\Lambda^0_{k,\ell})
&= \deg_q(\Lambda^1_{k-\ell,\ell})+\ell(k-\ell)
= \min\{\deg_q(\Lambda^1_{k-\ell,\ell}),\deg_q(\Lambda^2_{k-\ell,\ell})\}+\ell(k-\ell)\\
\deg_q(\Lambda^d_{k,\ell})
&= \deg_q(\Lambda^{d-1}_{k-\ell,\ell})+\ell(k-\ell)
\end{align*}

\item Suppose that $\ell$ is odd and $d\equiv 0\pmod 4$.
We have
\begin{align*}
\deg_q(\Lambda^0_{k,\ell})
&\leq \deg_q(\Lambda^0_{k,\ell-1})
= \deg_q(\Lambda^0_{k-\ell+1,\ell-1})+(\ell-1)(k-\ell+1) \\
\deg_q(\Lambda^d_{k,\ell})
&= \deg_q(\Lambda^d_{k,\ell-1})
=\deg_q(\Lambda^{d-1}_{k-\ell+1,\ell-1})+(\ell-1)(k-\ell+1)
\end{align*}

\item Suppose that $\ell$ is even and $d\equiv 3\pmod 4$.
We have
\begin{align*}
\deg_q(\Lambda^0_{k,\ell})
&\leq \deg_q(\Lambda^0_{k,\ell-1})
= \deg_q(\Lambda^1_{k-\ell+1,\ell-1})+(\ell-1)(k-\ell+1) \\
\deg_q(\Lambda^d_{k,\ell})
&= \deg_q(\Lambda^d_{k,\ell-1})
=\deg_q(\Lambda^{d-1}_{k-\ell+1,\ell-1})+(\ell-1)(k-\ell+1)
\end{align*}

\item Suppose that $\ell$ is even and $d\equiv 0\pmod 4$.
We have
\begin{align*}
\deg_q(\Lambda^0_{k,\ell})
&= \deg_q(\Lambda^0_{k-\ell,\ell})+\ell(k-\ell) \\
\deg_q(\Lambda^d_{k,\ell})
&= \deg_q(\Lambda^{d-1}_{k-\ell,\ell})+\ell(k-\ell)
\end{align*}
\end{enumerate}
So we can reduced the lemma to the situations which are considered in
Lemma~\ref{0414} or Lemma~\ref{0415}.
\end{proof}

\begin{lem}\label{0412}
Suppose that $d\equiv 1,2\pmod 4$.
Then
\[
\min\{\deg_q(\Lambda^1_{k,\ell}),\deg_q(\Lambda^2_{k,\ell})\}\leq\deg_q(\Lambda^d_{k,\ell}).
\]
\end{lem}
\begin{proof}
The proof is similar to that of Lemma~\ref{0416} and is omitted.
\end{proof}

\subsection{Degree bounds of unipotent characters of unitary groups}\label{0418}
\begin{prop}\label{0315}
Let $k$ be a non-negative integer and $\ell$ a positive integer.
Then
\[
\min\{\,\deg_q(\rho)\mid\rho\in\cale(\rmU_k(q),(1)),\ \text{$\rho$ is $\ell$-admissible}\,\}
=\frac{1}{2}(k-k_0)(k-\ell+k_0)
\]
where $k_0\equiv k\pmod\ell$ and $0\leq k_0<\ell$.
\end{prop}
\begin{proof}
Let $\rho\in\cale(\rmU_k(q),(1))$ and write $\rho=\rho_\Lambda$ for some $\ell$-admissible symbol $\Lambda\in\cals_{\rmU_k}$.
Let $d=|{\rm def}(\Lambda)|$.
Then we know that $d\leq\ell$.

First suppose that $k$ is even.
Then we know that $d\equiv 0,3\pmod 4$.
To achieves the minimum value of $\deg_q(\rho_\Lambda)$,
by Lemma~\ref{0316} and Lemma~\ref{0416}, we may assume that $\Lambda=\Lambda_{k,\ell}^0$,
and by Lemma~\ref{0307} we see that the minimum value of $\deg_q(\rho_\Lambda)$
is $(k-k_0)(k-\ell+k_0)/2$.

Next suppose that $k$ is odd.
Then we know that $d\equiv 1,2\pmod 4$.
To achieves the minimum value of $\deg_q(\rho_\Lambda)$,
by Lemma~\ref{0316} and Lemma~\ref{0412}, we only need to assume that
$\Lambda=\Lambda_{k,\ell}^1$ or $\Lambda_{k,\ell}^2$,
and by Lemma~\ref{0417} we see that the minimum value of $\deg_q(\rho_\Lambda)$
is $(k-k_0)(k-\ell+k_0)/2$, again.
\end{proof}

\begin{cor}\label{0317}
Suppose that $k\leq\ell$.
Then
\[
\min\{\,\deg_q(\rho)\mid\rho\in\cale(\rmU_k(q),(1)),\ \text{$\rho$ is $\ell$-admissible}\,\}=0.
\]
\end{cor}
\begin{proof}
If $k<\ell$, then $k_0=k$.
If $k=\ell$, then $k_0=0$.
For both cases, the corollary follows from Proposition~\ref{0315} immediately.
\end{proof}

\begin{proof}[Proof of Theorem~\ref{0408}]
Let $\rho'\in\cale(\rmU_n(q),(1))$ such that $\Theta\text{\rm -rk}(\rho')=k$
where $0\leq k<n$.
Then by (iii) of Proposition~\ref{0304}, we know that $\rho'=\underline\theta(\rho)$ for
some $(n-k)$-admissible unipotent representation $\rho\in\cale(\rmU_k(q),(1))$.
Moreover, we have $\deg_q(\rho')=\deg_q(\rho)+k(n-k)$.
For $\deg_q(\rho')$ to achieve its maximum value,
we let $\rho$ to be the Steinberg representation.
Then
\[
\deg_q(\rho')
=\frac{1}{2}k(k-1)+k(n-k)
=\frac{1}{2}k(2n-k-1).
\]
By Proposition~\ref{0315}, we see that the minimum value of $\deg_q(\rho')$ is
\[
\frac{1}{2}(k-k_0)(k-(n-k)+k_0)+k(n-k)
=\frac{1}{2}(k+k_0)(n-k_0).
\]
\end{proof}

\begin{exam}
Here we compute the degree bounds for unipotent representations of small and large $\Theta$-ranks.
If $k=0,n-1$, then $k_0=0$;
if $k=1$ and $n>2$, then $k_0=1$.
Hence we have
\[
\underline\deg_q(\rmU_n)_1^k=\begin{cases}
0, & \text{if $k=0$};\\
n-1, & \text{if $k=1$};\\
\frac{1}{2}n(n-1), & \text{if $k=n-1$}.
\end{cases}
\]
\end{exam}

%% file: sect05.tex
\section{Lusztig Correspondence for Unitary Groups}

\subsection{Lusztig correspondence for unitary groups}
Recall that for a rational maximal torus $T^*$ in the dual group $G^*$ containing $s$,
the Deligne-Lusztig virtual character $R^\bfG_{\bfT^*,s}$ is defined.

\begin{prop}[Lusztig]
There is a bijection
\[
\grL_s\colon\cale(G,(s))\rightarrow\cale(C_{G^*}(s),(1))
\]
such that $R^\bfG_{\bfT^*,s}\mapsto \varepsilon_\bfG\varepsilon_{C_{\bfG^*}(s)}R^{C_{\bfG^*}(s)}_{\bfT^*,1}$
where $C_{G^*}(s)$ denotes the centralizer in $G^*$ of $s$,
$\varepsilon_\bfG=(-1)^\kappa$ and $\kappa$ is the relative rank of\/ $\bfG$.
Moreover, we have
\begin{equation}\label{0203}
\dim\eta=\frac{|G|_{p'}}{|C_{G^*}(s)|_{p'}}\dim\grL_s(\eta)
\end{equation}
where $|G|_{p'}$ denotes greatest factor of\/ $|G|$ not divided by $p$,
$\epsilon_G=(-1)^{r}$ where $r$ is the $\bfF_q$-rank of\/ $G$.
\end{prop}
Let $\bfG$ be a unitary group, and let $\rho\in\cale(G,(s))$ for some semisimple $s\in G^*$.
We can write
\begin{equation}\label{0506}
C_{G^*}(s)=\prod_{i=1}^r\prod_{j=1}^{t_i}\GL_{k_{ij}}^{(-1)^i}(q^i)
\end{equation}
for some non-negative integers $r,t_i,n_{ij}$ such that $\sum_{i=1}^r\sum_{j=1}^{t_i}ik_{ij}=k$ where
$\GL^{+1}_{k_{ij}}=\GL^{+}_{k_{ij}}=\GL_{k_{ij}}$
and $\GL^{-1}_{k_{ij}}=\GL^{-}_{k_{ij}}=\rmU_{k_{ij}}$.
For $i=1$, we can let $t_1=q+1$ and each $j=1,\ldots,t_1$ corresponds an
eigenvalue $\lambda_j\in\overline\bfF_q$ (a fixed algebraic closure of $\bfF_q$) of $s$ such that $\lambda_j^{q+1}=1$.
Then for the Jordan decomposition $\grL_s\colon\cale(G,(s))\rightarrow\cale(C_{G^*}(s),(1))$
we can write
\begin{equation}\label{0308}
\grL_s(\rho)=\bigotimes_{i=1}^r\bigotimes_{j=1}^{t_i}\rho^{(ij)}
\end{equation}
for some $\rho^{(ij)}\in\cale(\GL_{k_{ij}}^{(-1)^i}(q^i),(1))$.
Note that $\rho^{(1j)}$ is a unipotent representation of $\rmU_{k_{1j}}(q)$.

\subsection{$\ell$-admissible representations of unitary groups}
Let $\rho$ be an irreducible representation of $\rmU_k(q)$.
Suppose that $\rho\in\cale(\rmU_k(q),(s))$ for some semisimple $s$ and write $\grL_s(\rho)$
as in (\ref{0308}).
Then $\rho$ is called \emph{$\ell$-admissible}
if each $\rho^{(1j)}$ is $\ell$-admissible for $j=1,\ldots,t_1$.
It is clear that if $\rho$ is $\ell$-admissible,
then $\rho$ is also $\ell'$-admissible for any $\ell'\geq\ell$,
and $\rho\chi$ is also $\ell$-admissible for any linear character $\chi$ of $\rmU_k(q)$.
The following results are proved in \cite{pan-degree-difference} proposition 5.15:

\begin{prop}\label{0306}
Consider the dual pair $(\rmU_k,\rmU_n)$ where $k\leq n$.
\begin{enumerate}
\item[(i)] If an irreducible representation $\rho\in\Irr(\rmU_k(q))$ is $(n-k)$-admissible,
then $\underline\theta(\rho)$ is defined and of\/ $\Theta$-rank $k$.
Moreover, we have
\begin{equation}
\deg_q(\underline\theta(\rho))=\deg_q(\rho)+k(n-k).
\end{equation}

\item[(ii)] An irreducible representation $\rho'\in\Irr(\rmU_n(q))$ is of\/ $\Theta$-rank $k$ if and only if
there is a linear character $\chi'$ of\/ $\rmU_n(q)$ such that
$\rho'\chi'=\underline\theta(\rho)$ for some $(n-k)$-admissible representatiom $\rho\in\Irr(\rmU_k(q))$.
\end{enumerate}
\end{prop}

\subsection{Some inequalities}

The following two easy lemmas will be used in Section~\ref{0510}.

\begin{lem}\label{0501}
Let $c,\ell$ be two constant numbers such that $0\leq c<\ell$.
For two numbers $x,y$ such that $0\leq x\leq\ell$, $0\leq y\leq\ell$, and either $x+y=c$ or $x+y=c+\ell$.
Then the function
\[
f(x,y)=x(\ell-x)+y(\ell-y)
\]
achieves its minimum value at either $(x,y)=(c,0)$ or $(0,c)$.
\end{lem}
\begin{proof}
Suppose that $x+y=c$.
Then $f(x,y)=-(x^2+y^2)+c\ell$.
So $f(x,y)$ achieves the value $c(\ell-c)$ at either $(x,y)=(0,c)$ or $(c,0)$.
And the value is minimal under the conditions $0\leq x<\ell$, $0\leq y<\ell$ and $x+y=c$.

Suppose that $x+y=c+\ell$.
Now $f(c,\ell)=f(\ell,c)=c(\ell-c)$.
Hence $f(x,y)>c(\ell-c)$ when $0\leq x<\ell$, $0\leq y<\ell$ and $x+y=c+\ell$.
\end{proof}

We need a generalization of Lemma~\ref{0501}:
\begin{lem}\label{0621}
Let $c,\ell$ be two constant numbers such that $0\leq c<\ell$.
For three numbers $x,y,z$ such that $0\leq x\leq \ell$, $0\leq y\leq \ell$, $0\leq z\leq \ell$,
and either $x+y+z=c$ or $x+y+z=c+\ell$.
Then the function
\[
f(x,y,z)=x(\ell-x)+y(\ell-y)+z(\ell-z)
\]
achieves its minimum value at $(x,y,z)=(c,0,0),(0,c,0)$ or $(0,0,c)$.
\end{lem}
\begin{proof}
For each fixed $z$, by Lemma~\ref{0501}, $f$, as a function of $x,y$,
achieves its minimum value at $(x,y)=(0,c-z)$ or $(c-z,0)$.
Now by Lemma~\ref{0501} again, the function
\[
f(0,y,z)=y(\ell-y)+z(\ell-z)
\]
achieves its minimum value at $(y,z)=(c,0)$ or $(0,c)$.
Similarly, the function \[
f(x,0,z)=x(\ell-x)+z(\ell-z)
\]
achieves its minimum value at $(x,z)=(c,0)$ or $(0,c)$.
So the lemma is proved.
\end{proof}

%% file: sect06.tex
\section{Character Degree Bounds for Unitary Groups}\label{0510}

\subsection{Jordan decomposition of representations}
Let $\bfG'=\rmU_n$, and let $\rho'\in\Irr(G)$ of $\Theta\text{\rm -rk}(\rho')=k$
where $0\leq k\leq n$.
Then from Proposition~\ref{0306} we know that there exists a linear character $\chi'$ of $G$ such that
$\rho'\chi'=\underline\theta(\rho)$ for the dual pair $(\bfG,\bfG')=(\rmU_k,\rmU_n)$
and some $(n-k)$-admissible representation $\rho\in\Irr(G)$.
Moreover, we have
\begin{equation}\label{0509}
\deg_q(\rho')=\deg_q(\rho)+k(n-k).
\end{equation}

Suppose $\rho\in\cale(G,(s))$ for some semisimple $s$, and write
$\grL_s(\rho)=\bigotimes_{i=1}^r\bigotimes_{j=1}^{t_i}\rho^{(ij)}$.
Now we rewrite (\ref{0506}) as
\[
C_{G^*}(s)=G^{(0)}\times G^{(1)}\times\cdots\times G^{(q+1)}
\]
where $G^{(0)}=\prod_{i=2}^r\prod_{j=1}^{s_i}\GL_{k_{ij}}((-q)^i)$,
and $G^{(j)}=\rmU_{k^{(j)}}(q)$ for $j=1,\ldots,q+1$ where $k^{(j)}=k_{1j}$ and $t_1=q+1$.
Let $k^{(0)}=\sum_{i=2}^rik_{ij}$.
Now we have $k=k^{(0)}+\sum_{j=1}^{q+1}k^{(j)}$.
Then by (\ref{0203}) we have
\begin{align}\label{0401}
\begin{split}
\grL_s(\rho) &= \rho^{(0)}\otimes\rho^{(1)}\otimes\cdots\otimes\rho^{(q+1)}, \\
\deg_q(\rho) &=\frac{1}{2}k(k+1)+I^{(0)}+\sum_{j=1}^{q+1}I^{(j)}
\end{split}
\end{align}
where
\begin{align}
\begin{split}
I^{(0)} &=\deg_q(\rho^{(0)})-\deg_q(|G^{(0)}|_{p'}), \\
I^{(j)} &=\deg_q(\rho^{(j)})-\frac{1}{2}k^{(j)}(k^{(j)}+1)\qquad\text{for }j=1,\ldots,q+1.
\end{split}
\end{align}
Note that to ensure $\rho$ to be $(n-k)$-admissible, we need each $\rho^{(j)}$ to be
$(n-k)$-admissible for $j=1,\ldots,q+1$.

\subsection{The maximum value}\label{0508}

\begin{lem}\label{0602}
Let $\bfG=\rmU_k$.
Suppose $\rho\in\cale(G,(s))$, and write
$\grL_s(\rho)=\bigotimes_{i=1}^r\bigotimes_{j=1}^{t_i}\rho^{(ij)}$.
If each $\rho^{(ij)}$ is the Steinberg representation of\/ $\GL_{k_{ij}}((-q)^i)$,
then $\deg_q(\rho)=\frac{1}{2}k(k-1)$.
\end{lem}
\begin{proof}
From (\ref{0401}), we have
\begin{align*}
\deg_q(\rho)
&=\deg_q(|\rmU_k(q)|_{p'})+\sum_{i=1}^r\sum_{j=1}^{s_i}\left[\deg_q(\rho^{(ij)})-\deg_q(|\GL_{k_{ij}}((-q)^i)|_{p'})\right] \\
&=\frac{1}{2}k(k+1)+\sum_{i=1}^r\sum_{j=1}^{s_i}\left[\frac{1}{2}ik_{ij}(k_{ij}-1)-\frac{1}{2}ik_{ij}(k_{ij}+1)\right] \\
&=\frac{1}{2}k(k+1)-\sum_{i=1}^r\sum_{j=1}^{s_i}ik_{ij} \\
&=\frac{1}{2}k(k+1)-k=\frac{1}{2}k(k-1).
\end{align*}
\end{proof}

\begin{lem}\label{0502}
Suppose that $0\leq k\leq n$.
Then
\[
\overline\deg_q(\rmU_n)^k=k(n-k)+\frac{1}{2}k(k-1).
\]
\end{lem}
\begin{proof}
Let $(\bfG,\bfG')=(\rmU_k,\rmU_n)$,
and let $\rho'$ be an irreducible representation of $G'$ of $\Theta$-rank $k$.
Because $\deg_q(\rho')=\deg_q(\rho'\chi')$ for any linear character $\chi'$ of $G'$,
we may just assume that $\rho'=\underline\theta(\rho)$ for some $(n-k)$-admissible
$\rho\in\Irr(G)$.

First suppose that $k=n$.
To achieve the maximum value of $\deg_q(\rho')$, by (\ref{0509}) and (\ref{0401}) we may take
$\rho\in\cale(G,(s))$ such that
\begin{itemize}
\item each $\rmU_{k^{(j)}}$ is a trivial unitary group, i.e., $k^{(j)}=0$, for $j=1,\ldots,q+1$;

\item each $\rho^{(ij)}$ is the Steinberg representation for $i\geq 2$ and $j=1,\ldots,t_i$.
\end{itemize}
So by Lemma~\ref{0602} we obtain $\deg_q(\rho')=\deg_q(\rho)=n(n-1)/2$, i.e.,
$\overline\deg_q(\rmU_n)^n=n(n-1)/2$.

Next suppose that $0\leq k<n$.
Note that the Steinberg representation of each $\rmU_{k^{(j)}}$ is $1$-admissible,
and hence it is $(n-k)$-admissible.
To achieve the maximum value of $\deg_q(\rho')$, we may take $\rho$ such that
each $\rho^{(ij)}$ is the Steinberg representation,
so we obtain $\deg_q(\rho')=k(k-1)/2+k(n-k)$.
\end{proof}

\subsection{Minimum value for $k=n$}

\begin{lem}\label{0608}
Suppose that $n\geq 2$.
Then
\[
\underline\deg_q(\rmU_n)^n=\begin{cases}
\frac{1}{4}n^2, & \text{if $n$ is even};\\
\frac{1}{4}(n^2+6n-15), & \text{if $n$ is odd, $n\geq 3$ and $n\neq 9$};\\
27, & \text{if $n=9$}.
\end{cases}
\]
\end{lem}
\begin{proof}
Let $(\bfG,\bfG')=(\rmU_k,\rmU_n)$ with $k=n$.
We know that if $\rho\in\cale(G,(s))$ for some semisimple $s$ is $0$-admissible,
then each $\bfG^{(j)}$ must be trivial for $j=1,\ldots,q+1$, i.e.,
$C_{\bfG^*}(s)=\bfG^{(0)}$.
There is no condition on $\rho^{(0)}$.
To achieve the minimum value of $\deg_q(\rho)$, we should take each $\rho^{(0)}$ to be the trivial representation,
and let $\deg_q(|G^{(0)}|_{p'})$ be as large as possible.
\begin{enumerate}
\item Suppose that $k$ is even.
We can let $G^{(0)}=\GL_{k/2}(q^2)$.
Then
\[
\deg_q(\rho)=\frac{1}{2}k(k+1)-2\cdot\frac{1}{2}\cdot\frac{k}{2}\left(\frac{k}{2}+1\right)
=\frac{1}{4}k^2.
\]

\item Suppose that $k$ is odd.
Now
\[
\Bigl|\GL_{(k-3)/2}(q^2)\times\rmU_1(q^3)\Bigr|_{p'}
=2\cdot\frac{1}{2}\cdot\frac{k-3}{2}\cdot\frac{k-1}{2}+3\cdot\frac{1}{2}\cdot 1\cdot 2
=\frac{1}{4}(k^2-4k+15).
\]
If $k$ is an odd multiple of $3$, then
\[
\Bigl|\rmU_{k/3}(q^3)\Bigr|_{p'}
=3\cdot \frac{1}{2}\cdot\frac{k}{3}\cdot\frac{k+3}{3}
=\frac{1}{6}k(k+3),
\]
and
\[
\frac{1}{4}(k^2-4k+15)-\frac{1}{6}k(k+3)=\frac{1}{12}k(k-18)+\frac{15}{4}
\begin{cases}
<0, & \text{if $k=9$};\\
=0, & \text{if $k=3,15$};\\
>0, & \text{otherwise}.
\end{cases}
\]
\begin{enumerate}
\item If $k=9$, we let $G^{(0)}=\rmU_{k/3}(q^3)$, and then
\[
\deg_q(\rho)=\frac{1}{2}k(k+1)-\frac{1}{6}k(k+3)=45-18=27.
\]

\item If $k\geq 3$ and $k\neq 9$,
we let $G^{(0)}=\GL_{(k-3)/2}(q^2)\times\rmU_1(q^3)$, and then
\[
\deg_q(\rho)
=\frac{1}{2}k(k+1)-\frac{1}{4}(k^2-4k+15)
=\frac{1}{4}(k^2+6k-15).
\]
\end{enumerate}
\end{enumerate}
\end{proof}

\subsection{Minimum values for $0\leq k<n$}
We first consider a special case:

\begin{lem}\label{0507}
Let $(\bfG,\bfG')=(\rmU_k,\rmU_n)$, and let $\rho\in\cale(G,(s))$ for some semisimple $s$ be $(n-k)$-admissible.
Suppose that $k<n$ and $C_{\bfG^*}(s)=\bfG^{(1)}\times\bfG^{(2)}$, i.e,
$\bfG^{(0)},\bfG^{(j)}$ are trivial for $j=3,\ldots,q+1$.
Then $\deg_q(\rho)$ achieves its minimum value when one of\/ $\bfG^{(1)},\bfG^{(2)}$ is trivial.
\end{lem}
\begin{proof}
Now we need each $\rho^{(j)}$ to be $(n-k)$-admissible for $j=1,2$.
So by Proposition~\ref{0315}, we have
\begin{align*}
\deg_q(\rho^{(j)})
&=\frac{1}{2}(k^{(j)}-k_0^{(j)})(k^{(j)}+k-n+k_0^{(j)}) \\
&=\frac{1}{2}(k^{(j)})^2-\frac{1}{2}k^{(j)}(n-k)+\frac{1}{2}k^{(j)}_0(n-k-k^{(j)}_0)
\end{align*}
where $k_0^{(j)}\equiv k^{(j)}\pmod{n-k}$ and $0\leq k_0^{(j)}<n-k$.
Now we have
\begin{align*}
I^{(0)} &= 0 \\
I^{(j)} &= -\frac{1}{2}k^{(j)}-\frac{1}{2}k^{(j)}(n-k)+\frac{1}{2}k^{(j)}_0(n-k-k^{(j)}_0)
\end{align*}
for $j=1,2$ and $k^{(1)}+k^{(2)}=k$.
Therefore
\begin{align*}
\deg_q(\rho)=\frac{1}{2}k(2k-n)+\frac{1}{2}k_0^{(1)}(n-k-k_0^{(1)})+\frac{1}{2}k_0^{(2)}(n-k-k_0^{(2)}).
\end{align*}
Let $c\equiv k\pmod{n-k}$ and $0\leq c<n-k$.
Because $k^{(1)}+k^{(2)}=k$,
$k_0^{(1)}+k_0^{(2)}$ is equal to either $c$ or $c+(n-k)$.
So By Lemma~\ref{0501}, $\deg_q(\rho)$ achieves its minimum value when one of $k_0^{(1)},k_0^{(2)}$ is $0$.
In particular, $\deg_q(\rho)$ achieves its minimum value when one of $k^{(1)},k^{(2)}$ is equal to $0$.
\end{proof}

\begin{cor}\label{0503}
Let $(\bfG,\bfG')=(\rmU_k,\rmU_n)$, and let $\rho\in\cale(G,(s))$ for some semisimple $s$ be $(n-k)$-admissible.
Suppose that $k<n$.
Then $\deg_q(\rho)$ achieves its minimum value when $C_{\bfG^*}(s)=\bfG^{(0)}\times\bfG^{(1)}$,
i.e., when $k^{(2)}=\cdots=k^{(q+1)}=0$.
\end{cor}
\begin{proof}
From (\ref{0401}), we have
\[
\deg_q(\rho) =\frac{1}{2}k(k+1)+I^{(0)}+\sum_{j=1}^{q+1}I^{(j)}
\]
where
$I^{(j)}=\deg_q(\rho^{(j)})-k^{(j)}(k^{(j)}+1)/2$ for $j=1,\ldots,q+1$.
Lemma~\ref{0507} tells us that $I^{(q)}+I^{(q+1)}$ achieves its minimum value when
one of $k^{(q)},k^{(q+1)}$ is equal to $0$.
We may assume that $k^{(q+1)}=0$ and repeat the same argument,
and then the corollary is concluded.
\end{proof}

\begin{lem}\label{0504}
Suppose that $n\geq 2$ and $0\leq k<n$.
Then
\begin{align*}
\underline\deg_q(\rmU_n)^k &=\begin{cases}
k(n-k)+\frac{1}{4}k^2, & \text{if $k$ even and $2n/3\leq k<n$};\\
k(n-k)+\frac{1}{4}(k-1)(k+3), & \text{if $k$ odd and $2n/3\leq k<n$};\\
(3k-n)(n-k), & \text{if\/ $n/2\leq k<2n/3$};\\
k(n-k), & \text{if\/ $0\leq k<n/2$}.
\end{cases}
\end{align*}
\end{lem}
\begin{proof}
Let $(\bfG,\bfG')=(\rmU_k,\rmU_n)$,
and let $\rho'$ be an irreducible representation of $G'$ of $\Theta$-rank $k$.
As in the proof of Lemma~\ref{0502},
we may assume that $\rho'=\underline\theta(\rho)$ for some $(n-k)$-admissible $\rho\in\cale(G,(s))$
for some semisimple $s$.
Now we want to find the minimum value of $\deg_q(\rho)$.
By Corollary~\ref{0503}, we may assume that $C_{\bfG^*}(s)=\bfG^{(0)}\times\bfG^{(1)}$.
Then we have $k^{(0)}+k^{(1)}=k$.
We want to determine the value of $k^{(0)}$ so that $\deg_q(\rho)$ achieves its minimum value.
Now from the proof of Lemma~\ref{0608} we have
\begin{align*}
I^{(0)} &= \begin{cases}
-\frac{1}{4}k^{(0)}(k^{(0)}+2), & \text{if $k^{(0)}$ is even};\\
-\frac{1}{4}[(k^{(0)})^2-4k^{(0)}+15], & \text{if $k^{(0)}$ is odd, $k^{(0)}\geq 3$ and $k^{(0)}\neq 9$}; \\
-18, & \text{if $k^{(0)}=9$},
\end{cases} \\
I^{(1)} &= -\frac{1}{2}k^{(1)}-\frac{1}{2}k^{(1)}(n-k)+\frac{1}{2}k^{(1)}_0(n-k-k^{(1)}_0).
\end{align*}
Then if $k^{(0)}$ is an even integer,
we have
\begin{align}\label{0612}
\begin{split}
\deg_q(\rho)
&= \frac{1}{2}k^2-\frac{1}{4}(k^{(0)})^2-\frac{1}{2}(k-k^{(0)})(n-k)
+\frac{1}{2}k_0^{(1)}(n-k-k_0^{(1)}) \\
&=\frac{1}{2}k(2k-n)+\frac{1}{4}(k^{(0)})^2+\frac{1}{2}k^{(0)}(n-k-k^{(0)})
+\frac{1}{2}k_0^{(1)}(n-k-k_0^{(1)});
\end{split}
\end{align}
if $k^{(0)}$ is an odd integer and $k^{(0)}\neq 9$,
we have
\begin{align}
\deg_q(\rho)
=\frac{1}{2}k(2k-n)-\frac{1}{4}\left[(k^{(0)})^2-2k^{(0)}(n-k+3)+15\right]
+\frac{1}{2}k_0^{(1)}(n-k-k_0^{(1)}).
\end{align}

Now we consider the following cases:
\begin{enumerate}
\item Suppose that $k$ is even.

\begin{enumerate}
\item Suppose that $2n/3\leq k<n$.
Then $0\leq n-k\leq k$ and $(n-k)\leq k-(n-k)$.
Because $0\leq k^{(0)}\leq k$,
the quadratic function $-[(k^{(0)})^2-2k^{(0)}(n-k)]/4$ in (\ref{0612}) achieves
its minimum value at $k^{(0)}=k$.
In this case, $k^{(1)}=k_0^{(1)}=0$ and $k_0^{(1)}(n-k-k_0^{(1)})/2$ also achieves its minimum value.
Hence $\deg_q(\rho)$ has its minimal value $k^2/4$,
and the minimum value of $\deg_q(\rho')$ is $k(n-k)+k^2/4$.

\item Suppose that $0\leq k\leq n/2$.
Then $0\leq k\leq n-k$.
Now from the expression of $\deg_q(\rho)$ in (\ref{0612}), we see that
$\deg_q(\rho)$ achieves its minimal value when $k^{(0)}=0$, $k^{(1)}=k_0^{(1)}=k$.
Now $\deg_q(\rho)=k(2k-n)/2+k(n-k-k)/2=0$,
and the minimum value of $\deg_q(\rho')$ is $0+k(n-k)=k(n-k)$.

\item Suppose that ${n}/2<k<2n/3$.
Then $0\leq n-k\leq k$ and $k-(n-k)<(n-k)$.
\begin{enumerate}
\item For the part $2n-3k\leq k^{(0)}\leq k$, by the same argument in (1),
we know that $\deg_q(\rho)$ has minimum value $k^2/4$ when
$k^{(0)}=k$.

\item For the part $0\leq k^{(0)}\leq 2n-3k$, we have $k^{(0)}<n-k$ and,
by (\ref{0612}) and Lemma~\ref{0501},
we see that $\deg_q(\rho)$ achieves its minimum value when $k^{(0)}=0$.
Now $k^{(1)}=k$, $k_0^{(1)}=k_0=k-(n-k)$ and then
$\deg_q(\rho)
=(k-k_0)(2k-n+k_0)/2
=(2k-n)(n-k)$.
\end{enumerate}
Now we compare the above two values:
\begin{align*}
\frac{1}{4}k^2-(2k-n)(n-k)
=\frac{1}{4}(3k-2n)^2>0.
\end{align*}
We see that for $0\leq k^{(0)}\leq k$, $\deg_q(\rho)$ has minimum value
$(2k-n)(n-k)$ and hence the minimum value of $\deg_q(\rho')$ is
\[
(2k-n)(n-k)+k(n-k)=(3k-n)(n-k).
\]
\end{enumerate}

\item Suppose that $k$ is odd.
\begin{enumerate}
\item Suppose that $2n/3\leq k<n$.
Because $n\geq 2$, so $k\geq 4/3$, and hence $k\geq 3$.
As in Case (1.a), we know that $\deg_q(\rho)$ achieves its minimum value as $k^{(0)}$ close to $k$.
\begin{enumerate}
\item
If we let $k^{(0)}=k-1$, $k^{(1)}=1$,
then $k_0^{(1)}=0$ if $k=n-1$, and $k_0^{(1)}=1$ if $k<n-1$,
and
\begin{align*}
\deg_q(\rho)
=\frac{1}{2}k^2-\frac{1}{4}(k-1)^2-\frac{1}{2}(n-k)+\frac{1}{2}(n-k-1)
=\frac{1}{4}(k^2+2k-3).
\end{align*}

\item If we let $k^{(0)}=k$,
then $k^{(1)}=0$, and, by Lemma~\ref{0608},
\[
\deg_q(\rho)=\begin{cases}
\frac{1}{4}(k^2+6k-15), & \text{if $k\neq 9$}; \\
27, & \text{if $k=9$}.
\end{cases}
\]
\end{enumerate}
It is clear that
\[
\frac{1}{4}(k^2+2k-3)\leq\begin{cases}
\frac{1}{4}(k^2+6k-15), & \text{if $k\geq 3$ and $k\neq 9$}; \\
27, & \text{if $k=9$}.
\end{cases}
\]

Therefore, $\deg_q(\rho)$ achieves its minimum value $(k^2+2k-3)/4$
by taking $k^{(0)}=k-1$.
Then the minimum value of $\deg_q(\rho')$ is
\[
\frac{1}{4}(k^2+2k-3)+k(n-k)
=k(n-k)+\frac{1}{4}(k-1)(k+3).
\]

\item Suppose that $0\leq k\leq n/2$.
This is the same as Case (1.b), $\deg_q(\rho)$ has minimum value $0$
as taking $k^{(0)}=0$.

\item Suppose that $n/2<k<2n/3$.
This is the same as Case (1.c), $\deg_q(\rho)$ has minimum value $(2k-n)(n-k)$
as taking $k^{(0)}=0$.
\end{enumerate}
\end{enumerate}

\end{proof}

\subsection{Proof of Theorem~\ref{0606}}\label{0505}

\begin{proof}[Proof of Theorem~\ref{0606}]
An irreducible representation $\rho'$ of $\rmU_n(q)$ is of $\Theta$-rank $0$
if and only if $\rho'$ is a linear character.
So it is obvious that
\[
\overline\deg_q(\rmU_0)^0
=\underline\deg_q(\rmU_0)^0
=\overline\deg_q(\rmU_1)^0
=\underline\deg_q(\rmU_1)^0
=0.
\]
So from now on, we will assume that $n\geq 2$.
For the value $\overline\deg_q(\rmU_n)^k$, it is proved in Lemma~\ref{0502}.
For the $\underline\deg_q(\rmU_n)^k$, it is proved in Lemma~\ref{0608} for $k=n$;
and it is proved in Lemma~\ref{0504} for $0\leq k<n$.
\end{proof}

\begin{rem}\label{0601}
Let $\rho\in\Irr(\rmU_n(\grk))$ with $\Theta\text{\rm -rk}(\rho)=k$.
An upper bound and a lower bound of $\dim(\rho)$ of a given \emph{level} $\grl(\rho)$
are given in \cite{GLT01}.
It is known that $\grl(\rho)=\Theta\text{\rm -rk}(\rho)$.
Then Guralnick-Larson-Tiep have the estimate:
\[
\frac{1}{2}q^{k(n-k)}\leq \dim(\rho)\leq q^{nk}
\]
(\cf..~\cite{GLT01} theorem 1.2), i.e.,
\begin{equation}\label{0613}
k(n-k)\leq \deg_q(\rho)\leq nk.
\end{equation}

\begin{itemize}
\item
The gap between the upper bound estimate in (\ref{0613}) and our maximum value in Theorem~\ref{0606} is
\[
nk-\left[k(n-k)+\frac{1}{2}k(k-1)\right]=\frac{1}{2}k(k+1)
\]
which increases as $k$ increases to $n$.

\item
For the lower bound, from Proposition~\ref{0306},
we can see that the difference between $\underline\deg_q(\rmU_n)^k$ and the lower bound estimate in (\ref{0613})
is the minimum value of $\deg_q(\rho)$ among all $(n-k)$-admissible characters $\rho\in\cale(\rmU_k(q))$.
If $0\leq k\leq n/2$, the trivial representation of $\rmU_k(q)$ is $(n-k)$-admissible (\cf.~Corollary~\ref{0317}),
so the lower bound estimate in (\ref{0613}) is sharp.
However, the gap increases quickly as $k$ increases from $k/2$ to $n$.
\end{itemize}
\end{rem}